\documentclass[12pt, requno]{amsart}
\usepackage{amsmath}
\usepackage{amssymb}
\usepackage{epsfig}
\usepackage{graphicx}
\usepackage{color}
\usepackage{fullpage}
\definecolor{shadecolor}{gray}{0.875}
\usepackage{amscd}
\usepackage{comment}
\usepackage{hyperref}
\usepackage{tikz-cd}

\numberwithin{equation}{section}

\input xy
\xyoption{all}

\calclayout
\allowdisplaybreaks[3]

\theoremstyle{plain}
\newtheorem{prop}{Proposition}[section]

\newtheorem{theo}[prop]{Theorem}
\newtheorem{coro}[prop]{Corollary}

\newtheorem{lemm}[prop]{Lemma}
\newtheorem{assu}[prop]{Assumption}

\theoremstyle{definition}
\newtheorem{defi}[prop]{Definition}

\newtheorem{conj}[prop]{Conjecture}
\newtheorem{pconj}[prop]{Provisional Conjecture}

\newtheorem{rema}[prop]{Remark}

\newtheorem{exam}[prop]{Example}

\def\rH{{\mathrm H}}

\def\Pic{\mathrm{Pic}}

\def\Nef{\mathrm{Nef}}

\def\Spec{\mathrm{Spec}}

\def\Pic{\mathrm{Pic}}

\def\Sec{\mathrm{Sec}}

\makeatother
\makeatletter

\author{Sho Tanimoto}
\address{Graduate School of Mathematics, Nagoya University, Furocho Chikusa-ku, Nagoya, 464-8602, Japan}
\email{sho.tanimoto@math.nagoya-u.ac.jp}

\title[The linear growth conjecture for del Pezzo fibrations]{On the linear growth conjecture \\ for del Pezzo fibrations}

\begin{document}
%\date{\today}

\maketitle

\begin{abstract}
We prove an approximation of the linear growth conjecture for cubic and quartic del Pezzo surfaces defined over global function fields $\mathbb F_q(B)$ when the characteristic $p$ and size $q$ are sufficiently large. We also provide a refinement of geometric Manin's conjecture in positive characteristic.
\end{abstract}

\tableofcontents

\section{Introduction}

The distribution of rational points on algebraic varieties defined over global fields is a fascinating subject, and there are various conjectures in this direction including, but not limited to, Colliot-Th\'el\`ene's conjecture for rationally connected varieties, Lang--Vojta's conjecture, Vojta's conjecture, and Manin's conjecture. Manin's conjecture  predicts the asymptotic formula for the counting function of rational points on a smooth Fano variety. Over number fields, the current version of Manin's conjecture is the outcome of a series of works \cite{FMT, BM, Peyre, BT, Peyre03, Peyre17, LST18, LS24} by various mathematicians including, but not limited to, Victor Batyrev, Yuri Manin, Emmanuel Peyre, and Yuri Tschinkel.
In characteristic $p$, Manin's conjecture was pioneered by Victor Batyrev \cite{Bat88}, Emmanuel Peyre \cite{Peyre12}, and David Bourqui \cite{Bourqui03, Bourqui11}, and Brian Lehmann and the author gave the first attempt to formulate geometric Manin's conjecture in positive characteristic in \cite{LT26}.

Another related conjecture is the linear growth conjecture. Over the global function field $K = \mathbb F_q(B)$, this is stated as follows: let $X$ be a smooth geometrically globally $F$-regular and geometrically integral Fano variety defined over $K$. Let $h_{-K_X} : X(K) \to \mathbb N$ be the logarithmic anticanonical height. We define the counting function as
\[
N(\mathbb F_q, U, h) := \#\{ x \in U(K) \,|\, h_{-K_X}(x) \leq h\},
\]
where $U \subset X$ is a Zariski open subset. Here is the conjecture:
\begin{conj}
There exists a proper closed subset $V \subset X$ such that for any $\epsilon > 0$, we have
\begin{equation}
\label{equation:linear}
N(\mathbb F_q, X \setminus V, h) = o(q^{h(1 + \epsilon)}),
\end{equation}
as $h \to \infty$.
\end{conj}

A recent major breakthrough regarding this conjecture is \cite{Glas25}. In this paper, Glas showed that for any del Pezzo surface $X$ of degree $1 \leq  d \leq 5$ defined over a finite field $\mathbb F_q$, there is some constant $C_d$ only depending on $d$ such that assuming $q^\epsilon > C_d$, (\ref{equation:linear}) holds for $X\times_{\mathbb F_q} \Spec \, \mathbb F_q(B)$. Our main results are a version of this result for non-trivial del Pezzo fibrations.

\subsection{Main results}

\subsubsection{Cubic and quartic del Pezzo surfaces}

Let $k = \mathbb F_q$ be a finite field of characteristic $p \geq 11$ and $B$ be a smooth geometrically integral projective curve defined over $k$. We let $K = k(B)$.
We denote the base change of $B$ to an algebraic closure $\overline{k}$ by $B_{\overline{k}}$ and so on.
Let $X$ be a smooth del Pezzo surface of degree $d$ defined over $K$ where $d = 3, 4$.
Let $V \subset X$ be the union of $-K_X$-lines. Here is our main theorem:
\begin{theo}
\label{theo:mainI}
There exist a constant $\mathsf R_d$ only depending on $d$ and another constant $\mathsf C_{X_{\overline{k}}}$ only depending on $X_{\overline{k}}$ such that for any $0 < \epsilon \leq 1$, if $q^{\epsilon} > \mathsf C_{X_{\overline{k}}}$ and $p > \mathsf R_d$ hold, then we have
\[
N(\mathbb F_{q}, X \setminus V, h) = o(q^{h(1 + \epsilon)}),
\]
as $h \to \infty$.
\end{theo}

\subsubsection{Other del Pezzo surfaces}

Let $k = \mathbb F_q$ be a finite field of characteristic $p \geq 11$ and $B$ be a smooth geometrically integral projective curve defined over $k$. We let $K = k(B)$.
Let $X$ be a smooth del Pezzo surface of degree $d$ defined over $K$ where $d \geq 1$.
Let $V \subset X$ be the union of $-K_X$-lines. 
We work under the following assumption:
\begin{assu}
\label{assu:semiample}
There exists a del Pezzo fibration $\pi : \mathcal X_{\overline{k}} \to B_{\overline{k}}$ defined over $\overline{k}$ such that
\begin{enumerate}
\item $\pi_{\overline{k}}$ is flat;
\item $\mathcal X_{\overline{k}}$ is a geometrically integral and Gorenstein projective threefold with only terminal singularities;
\item the anticanonical divisor $-K_{\mathcal X_{\overline{k}}/B_{\overline{k}}}$ is $\pi$-relatively nef; and
\item the generic fiber $\mathcal X_{{\overline{k}}, \eta}$ is isomorphic to $X_{\overline{k}}$.
\end{enumerate}
Such a model is called a Gorenstein terminal model in this paper.
\end{assu}

For cubic and quartic del Pezzo surfaces $X$, it is known that such a model always exists over $\overline{k}$ if the characteristic is $>2$. This follows from the existence of standard models by Koll\'ar and Kitagawa (\cite{Kollar97} and \cite{Kitagawa}). In particular, Theorem~\ref{theo:mainI} is a consequence of the following theorem:

\begin{theo}
\label{theo:mainII}
We suppose that Assumption~\ref{assu:semiample} holds.
Then there exist a constant $\mathsf R_d$ only depending on $d$ and another constant $\mathsf C_{X_{\overline{k}}}$ only depending on $X_{\overline{k}}$ such that for any $0 < \epsilon \leq 1$, if $q^\epsilon > \mathsf C_{X_{\overline{k}}}$ and $p > \mathsf R_d$ hold, then we have
\[
N(\mathbb F_q, X \setminus V, h) = o(q^{h(1 + \epsilon)}),
\]
as $h \to \infty$.
\end{theo}

\subsubsection{Other results}

Other than results mentioned above, we have the following goals we achieve in this paper too:
\begin{itemize}
\item a refinement of geometric Manin's conjecture in positive characteristic first formulated in \cite{LT26} (Section~\ref{sec:GMC});
\item geometric exceptional sets of Manin's conjecture over global function fields in the sense of \cite{LST18} (Section~\ref{sec:exceptional}) for geometrically globally $F$-regular smooth del Pezzo surfaces.
%\item Comparison of two counting functions in geometric Mannin's conjecture (Section~\ref{subsec:twocounting}).
\end{itemize}

For a refinement of geometric Manin's conjecture, we define geometric invariants $$a(K, X, L), b(K, X, L),$$ appearing in Manin's conjecture even when $X$ is regular but may not be smooth. This is necessary because over an imperfect field, a smooth resolution may not exist and we can only hope the existence of regular models. Using this definition, we refine the conjectural exceptional sets of Manin's conjecture proposed in \cite{LT26}.

For geometric exceptional sets for geometrically globally $F$-regular del Pezzo surfaces, we show that the exceptional set consists of rational points coming from accumulating subcurves (Theorem~\ref{theo:exceptional}). In the light of \cite{Gao23}, we expect that this exceptional set could be a Zariski dense thin set.

%For comparison of two counting functions in geometric Manin's conjecture, \cite{LT26} proposed two counting function $N_{\mathrm{stand}}(\pi, d)$ and $N_{\mathrm{Manin}}(\pi, d)$ for a Fano fibration $\pi : \mathcal X \to B$, and conjectured that the difference of two functions is negligible. We confirm this prediction for del Pezzo fibrations.

\subsection{History}

\subsubsection{The linear growth conjecture for del Pezzo surfaces}

For split quintic del Pezzo surfaces, Manin's conjecture is known by \cite{delaBre} over $\mathbb Q$ and \cite{BD24} over number fields. For non-split quintic del Pezzo surfaces with conic bundle structures, we have upper bounds and lower bounds of the correct magnitude by \cite{HBL25}. For smooth quartic del Pezzo surfaces with conic fibrations, the  lower bounds and upper bounds of the correct magnitude are known by \cite{BS19} when quartic del Pezzo surfaces admit conic bundle structures.
For cubic surfaces, the best unconditional bounds are $\mathsf B^{\frac{12}{7}+ \epsilon}$ by \cite{Sal15}. In \cite{Heath-Brown97}, Heath-Brown showed that for cubic surfaces containing three rational coplanar lines, the upper bounds can be improved to $\mathsf B^{\frac{4}{3}+\epsilon}$.
Over global function fields, we are only aware of \cite{Glas25}.
This established an approximation of the linear growth conjecture for del Pezzo surfaces defined over finite fields.

\subsubsection{Del Pezzo fibrations}

The space of sections of del Pezzo fibrations is a fascinating subject. This was pioneered by Hassett--Tschinkel in \cite{HT14} and \cite{HT12}, and they explored the geometry of the Abel--Jacobi mapping for the space of sections. The geometry of the space of sections, including their dimensions and irreducibility, was further studied by Lehmann and the author in \cite{LT19} and \cite{LT21}. Recently there are significant activities on Manin's conjecture for del Pezzo surfaces defined over global function fields attested by \cite{DLTT25, Tan25, TT26, FHL26, Tani_dP4}. The most important is the homological sieve method developed in \cite{DLTT25}.

\bigskip

\noindent
{\bf Acknowledgements:}
The author would like to thank Brian Lehmann for teaching him Proposition~\ref{prop:globalFregular}.
The author would like to thank Hiromu Tanaka for comments on the paper.

The author was partially supported by JST FOREST program Grant number JPMJFR212Z and by JSPS KAKENHI Grant-in-Aid (B) 23K25764.

\

\noindent
{\bf AI disclosure:}
The bottleneck of this paper was how to generalize results in \cite[Section 6]{LT21} to positive characteristic. Originally the author believed that the only way to achieve this was to extend certain results in \cite{LRT26}. Lacking ideas, the author asked ChatGPT Astra to generalize \cite[Section 6]{LT21} to positive characteristic. First ChatGPT produced an example showing why a verbatim generalization does not work, and the author suggested assuming that the characteristic is sufficiently large. Then ChatGPT found a route using a weaker statement of \cite[Lemma 6.2]{LT21} achieving not a uniform bound on the number of general points which sections of dominant non-free components can go through, but a bound depending on heights. ChatGPT realized that such a weaker statement is enough to achieve the main results of \cite[Section 6]{LT21}. This leads to a statement assuming that the characteristic of the ground field is sufficiently large depending on the underlying variety $\mathcal X$. Then the author asked ChatGPT to achieve a uniform bound not depending on $\mathcal X$, and ChatGPT found such a uniform bound. These interactions resulted in some statements and proofs in Section~\ref{sec:dominant_non-free}. Aside from \cite[Section 6]{LT21} itself, the main idea in this section is due to ChatGPT, but not the author. Also the interaction with ChatGPT helped to produce the proof of Proposition~\ref{prop:norigid} and the contents of the appendix in Section~\ref{sec:appendix}. The paper itself was developed and written by the author who is responsible for correctness. Moreover ChatGPT was used to check the correctness of the paper and proofread it. This led to a minor revision of the paper which was carried out by the author. The overall ideas of the paper including the refinement of geometric Manin's conjecture in positive characteristic, the study of exceptional sets for smooth geometrically globally $F$-regular del Pezzo surfaces, and applications of a positive characteristic version of \cite{LT21} to an approximation of the linear growth conjecture are due to the author, but not AI.

\section{Preliminaries}

Let $k$ be a perfect field of positive characteristic. A variety is a separated integral scheme of finite type over $k$. A component of a scheme is an irreducible component unless otherwise specified. We always endow a component with the reduced scheme structure.

Let $X$ be a projective variety defined over a field $K$. Let $N^1(X)$ be the space of $\mathbb R$-Cartier divisors modulo numerical equivalence and $N_1(X)$ be the space of real $1$-cycles modulo numerical equivalence. Note that $N^1(X)$ and $N_1(X)$ are dual to each other via the intersection pairing. We denote the pseudo-effective cones of divisors and curves by
\[
\overline{\mathrm{Eff}}^1(X), \quad \overline{\mathrm{Eff}}_1(X),
\]
respectively. We also denote the nef cones of divisors and curves by
\[
\mathrm{Nef}^1(X), \quad \mathrm{Nef}_1(X)
\]
respectively.

Let $N_1(X)_{\mathbb Z} \subset N_1(X)$ be the lattice generated by integral $1$-cycles.
For any subset $\mathsf C \subset N_1(X)$, we define
\[
\mathsf C_{\mathbb Z} =\mathsf C \cap N_1(X)_{\mathbb Z}.
\]

\subsection{Integral models and height functions}
Let $k$ be a perfect field.
Let $B$ be a geometrically integral smooth projective curve defined over $k$.
We denote the function field of $B$ by $K(B)$.
First, we introduce the protagonist of this paper:

\begin{defi}
We say $\pi : \mathcal X \to B$ is a Fano fibration if the following properties hold:
\begin{itemize}
\item $\mathcal X$ is a geometrically integral normal Gorenstein projective variety with terminal singularities;
\item $\pi$ is flat and projective; and
\item the generic fiber $\mathcal X_\eta$ is a geometrically integral smooth Fano variety over $K(B)$.
\end{itemize}
We say $\pi : \mathcal X \to B$ is a del Pezzo fibration if $\mathcal X_\eta$ is a del Pezzo surface.
\end{defi}

For del Pezzo fibrations, one can find better birational models:

\begin{defi}
We say a del Pezzo fibration $\pi : \mathcal X \to B$ is a standard model if 
\begin{itemize}
\item every fiber of $\pi$ is geometrically integral; and
\item $-mK_{\mathcal X}$ is a relatively $\pi$-ample Cartier divisor where
\[
m = 
\begin{cases}
1 & \text{ if $(-K_{\mathcal X_\eta})^2 \geq 3$}\\
2 & \text{ if $(-K_{\mathcal X_\eta})^2 =2$}\\
6 & \text{ if $(-K_{\mathcal X_\eta})^2 =1$}.
\end{cases}
\]
\end{itemize}
\end{defi}

The existence of standard models has been established for an algebraically closed field of characteristic $0$ by \cite[1.10 Theorem and 1.15 Theorem]{Corti96} and \cite[Theorem 1.4]{AFK}. In positive characteristic, it is known for del Pezzo surfaces of degree $\leq 4$ except in low characteristics by \cite[Proposition 6.4.1]{Kollar97}, \cite[Theorem 1.4 and Theorem 4.5]{AFK}, and \cite[Theorem 1.5]{Kitagawa}. 
For our main results, the following weaker notion will suffice:
\begin{defi}
We say a del Pezzo fibration $\pi : \mathcal X \to B$ is a semiample model if $\mathcal X$ is geometrically factorial
and $-K_{\mathcal X}$ is a relatively $\pi$-big and nef Cartier divisor.

\end{defi}

\begin{lemm}
\label{lemm:semiample}
Assume that $k$ is an algebraically closed field of characteristic $> 5$.
For any del Pezzo surface $X$ of degree $3$ or $4$ defined over $K(B)$, a semiample model of $X$ exists.
\end{lemm}

\begin{proof}
One may argue as in \cite[Corollary 3.6]{Tani_dP4}.
\end{proof}

Let $L$ be a $\mathbb Q$-Cartier divisor on $\mathcal X$ and $\sigma : B \to \mathcal X$ be a section of $\pi$. We define the height of $\sigma$ with respect to $L$ by
\[
h_L(\sigma) = \deg (\sigma^*L).
\]
When $L$ is the relative anticanonical divisor $-K_{\mathcal X/B}$ we call it the anticanonical height.
One key property of height functions is the Northcott property:

\begin{prop}
\label{prop:northcott}
Let $\pi : \mathcal X \to B$ be a dominant projective morphism from a projective scheme over $k$. Let $L$ be a $\mathbb Q$-Cartier divisor on $\mathcal X$ such that its restriction to the generic fiber $\mathcal X_\eta$ is ample. For any fixed constant $T$, the classes of sections $\sigma : B\to \mathcal X$ such that $h_L(\sigma)\leq T$ form a bounded subset of $N_1(\mathcal X)_{\mathbb Z}$.
\end{prop}
\begin{proof}
The proof of \cite[Lemma 2.6]{LT19} applies without any modification.
\end{proof}

One consequence of this proposition is that $L.C$ achieves the minimum when $C$ runs over all sections of $\pi$:

\begin{defi}
Let $\pi : \mathcal X \to B$ be a Fano fibration and $L$ be a $\mathbb Q$-Cartier divisor on $\mathcal X$ such that $L|_{\mathcal X_\eta}$ is ample. We define $\mathrm{neg}(\mathcal X/B, L)$ to be the smallest value of $L.\sigma(B_{\overline{k}})$ as we vary $\sigma$ over all sections of $\pi_{\overline{k}}$.
\end{defi}

\subsection{Moduli space of sections}

Let $k$ be a perfect field and $B$ be a geometrically integral smooth projective curve defined over $k$.
Let $\pi : \mathcal X \to B$ be a Fano fibration. In this section, we will work under the following assumption:
\begin{assu}
The variety $\mathcal X$ is a locally complete intersection.
\end{assu}

We let $\mathrm{Sec}(\mathcal X/B)$ be the space of sections of $\pi$, i.e., the Zariski open subscheme of the Hilbert scheme $\mathrm{Hilb}(\mathcal X)$ parametrizing sections of $\pi$.

\subsubsection{Expected dimension}

A key lemma is:

\begin{lemm}
Assume that $\mathcal X$ is lci. Then for any component $M$ of $\mathrm{Sec}(\mathcal X/B)$, we have
\[
\dim \, M \geq -K_{\mathcal X/B}.\sigma(B) + (\dim \, \mathcal X -1)(1-g(B)),
\]
where $[\sigma : B \to \mathcal X] \in M$ and $g(B)$ is the genus of $B$.
We call the right hand side the expected dimension of $M$.
\end{lemm}

\begin{proof}
Let $C \subset \mathcal X$ be the image of a section parametrized by $M$. Since $\mathcal X$ is lci, it is realized as a locally complete intersection in a smooth variety $Y$.
We denote the conormal sheaves by $\mathcal C_{C/\mathcal X}, \mathcal C_{C/Y}, \mathcal C_{\mathcal X/Y}$ respectively. Then we have the exact sequence
\[
i^*\mathcal C_{\mathcal X/Y} \to \mathcal C_{C/Y} \to \mathcal C_{C/\mathcal X} \to 0,
\]
where $i : C \to \mathcal X$ is the embedding. Since $\mathcal X$ is lci in $Y$, $i^*\mathcal C_{\mathcal X/Y}$ is a locally free sheaf, so $i^*\mathcal C_{\mathcal X/Y}$ is torsion free.
Since $\pi$ is generically smooth, we conclude that the first map of the above exact sequence is injective. 

It follows from \cite[Chapter I.2, Theorem 2.15.2]{Kollar} that we have
\[
\dim \, M \geq \dim_k \mathrm{Hom}(\mathcal C_{C/\mathcal X}, \mathcal O_C) - \dim \mathrm{Ext}^1(\mathcal C_{C/\mathcal X}, \mathcal O_C).
\]
Using the vanishing of extension groups, the right hand side is equal to 
$\chi(\mathcal C_{C/\mathcal X}, \mathcal O_C)$. Then the above exact sequence shows that we have
\[
\chi(\mathcal C_{C/\mathcal X}, \mathcal O_C) = \chi(\mathcal C_{C/Y}, \mathcal O_C) - \chi(i^*\mathcal C_{\mathcal X/Y}, \mathcal O_C).
\]
Since $i^*\mathcal C_{\mathcal X/Y}$ and $\mathcal C_{C/Y}$ are locally free, the Riemann--Roch theorem shows that we have
\begin{align*}
\chi(\mathcal C_{C/Y}, \mathcal O_C) - \chi(i^*\mathcal C_{\mathcal X/Y}, \mathcal O_C) &= \chi(\mathcal N_{C/Y}) - \chi(i^*\mathcal N_{\mathcal X/Y}) \\ &= -K_{\mathcal X/B}.C + (\dim \, \mathcal X -1)(1-g(B)),
\end{align*}
where $\mathcal N_{C/Y}, \mathcal N_{\mathcal X/Y}$ are normal bundles.
Thus our assertion follows.
\end{proof}

For del Pezzo fibrations, we can combine the above lemma with the following:

\begin{lemm}
\label{lemm:lci}
Let $\pi : \mathcal X \to B$ be a del Pezzo fibration.
Then $\mathcal X$ is geometrically lci.
\end{lemm}

\begin{proof}
This follows from \cite[Theorem 6.4]{Tanaka25}.
\end{proof}

\subsubsection{Compactifications}

One can realize $\mathrm{Sec}(\mathcal X/B)$ as the open substack of the moduli stack of stable maps of genus $g(B)$, i.e., $\overline{\mathcal M}_{g(B), 0}(\mathcal X)$. Moreover any section admits no non-trivial automorphism, so this moduli stack is actually an open subscheme of the coarse moduli space $\overline{M}_{g(B), 0}(\mathcal X)$. For each component $M\subset \mathrm{Sec}(\mathcal X/B)$, we denote its closure in $\overline{M}_{g(B), 0}(\mathcal X)$ by $\overline{M}$. Note that such a component parametrizes stable maps consisting of one section $+$ $\pi$-vertical rational curves.

\subsection{Relatively free sections}

Let $k$ be an algebraically closed field.
One of the key notions for sections of Fano fibrations is the following:

\begin{defi}
Let $\pi : \mathcal X \to B$ be a Fano fibration. Let $\sigma : B \to \mathcal X$ be a section such that the image $\sigma(B)$ is contained in the smooth locus of $\mathcal X$. 

We say $\sigma$ is relatively generically free if the normal bundle $\mathcal N_{\sigma}$ is generically globally generated and $\mathrm{H}^1(B, \mathcal N_{\sigma}) = 0$.

We say $\sigma$ is relatively  free if the normal bundle $\mathcal N_{\sigma}$ is globally generated and $\mathrm{H}^1(B, \mathcal N_{\sigma}) = 0$.

We say $\sigma$ is HN-free if $\mu^{\mathrm{min}}(\mathcal N_{\sigma}) \geq 2g(B)$ where $\mu^{\mathrm{min}}(\mathcal N_{\sigma})$ is the minimal slope of $\mathcal N_{\sigma}$.
\end{defi}

\begin{lemm}
We have the following implications:
\[
\text{HN-free $\implies$ relatively free $\implies$ relatively generically free}.
\]
\end{lemm}

\begin{proof}
The first implication follows from \cite[Lemma 3.6]{LRT26}. Note that the ground field in \cite{LRT26} is $\mathbb C$, but this assertion is valid over any algebraically closed field. The second implication follows from the definition.
\end{proof}

A key property of relatively free sections is the following lemma:

\begin{lemm}
Let $\sigma : B \to \mathcal X$ be a relatively generically free section. Then $\mathrm{Sec}(\mathcal X/B)$ is smooth at $\sigma$ and a unique component $M$ containing $\sigma$ has expected dimension. Moreover $M$ is a dominant component, i.e., the universal family $\mathcal U \to M$ admits the dominant evaluation map $\mathrm{ev} : \mathcal U \to \mathcal X$.
\end{lemm}

\begin{proof}
The first assertion follows from \cite[Chapter I.2. 2.8 Theorem]{Kollar} and \cite[Chapter I.2. 2.14 Proposition]{Kollar}. The second assertion follows from \cite[Lemma 3.6(1)]{LRT26}
\end{proof}

\section{Geometric Manin's conjecture in positive characteristic: update}
\label{sec:GMC}

Brian Lehmann and the author gave the first attempt to formulate geometric Manin's conjecture in characteristic $p$ in \cite{LT26}. In this section, we would like to update this conjecture. The main difference from \cite{LT26} is that we introduce a way to define geometric invariants in Manin's conjecture not just for smooth projective varieties but also regular projective varieties which may not be smooth over our global function field. One main reason for this is that for a projective variety $X$ over an imperfect field $K$, one cannot hope the existence of a smooth resolution, i.e., a birational projective morphism $\beta : \widetilde{X} \to X$ such that $\widetilde{X}$ is smooth over $K$, but we can only hope that $\widetilde{X}$ is regular.
For this reason, it is necessary to extend our geometric invariants to regular projective varieties.

\subsection{Generic geometric invariants}

Our goal is to define the geometric invariants of Manin's conjecture for regular projective varieties.
First we recall the following definition:

\begin{defi}
Let $K$ be a field and $X$ be a regular quasi-projective variety defined over $K$, but $X$ may not be smooth over $K$. Then $X$ is a local complete intersection in a projective space, and it is Cohen--Macaulay. In particular, the dualizing sheaf $\omega_{X/K}$ exists as an invertible sheaf and we define the canonical divisor $K_X$ as a Cartier divisor on $X$ such that $\omega_{X/K} \cong \mathcal O(K_X)$.
Note that the dualizing sheaf does not need to be isomorphic to $\wedge^{\dim \, X}\Omega_{X/K}$.
\end{defi}

Next we define the Fujita invariants:
\begin{defi}
Let $K$ be a field and $X$ be a regular projective variety defined over $K$. Let $L$ be a big and nef $\mathbb Q$-divisor on $X$. We define the Fujita invariant by
\[
a(K, X, L) = \min\{ t \in \mathbb R \, |\, t[L] + [K_X] \in \overline{\mathrm{Eff}}^1(X) \}.
\]
When $L$ is nef but not big, we set $a(K, X, L) = \infty$.
\end{defi}

\begin{exam}
\label{exam:curves}
Let $C$ be a regular projective curve defined over $K$. Then the Riemann--Roch theorem and Serre's duality imply that we have
\[
\deg (K_C) = 2p_a(C)-2,
\]
where $p_a(C)$ is the arithmetic genus of $C$.

Let $L$ be an ample divisor on $C$. Then we have
\[
a(K, C, L) =
\begin{cases}
\frac{2}{L.C} & \text{ if $p_a(C) = 0$}\\
0 & \text{ if $p_a(C) = 1$}\\
<0 &\text{ if $p_a(C) \geq 2$}.
\end{cases}
\]
It is natural to wonder if this Fujita invariant explains the counting behavior of $C(K)$. Section~\ref{sec:appendix} confirms this prediction. Note that when $p_a(C) = 0$ and $C(K) \neq \emptyset$, we have $C \cong \mathbb P^1$. See Section~\ref{sec:appendix}.
\end{exam}

The following proposition is analogous to \cite[Proposition 2.7]{HTT15}

\begin{prop}
\label{prop:a-invariant}
Let $\beta : \widetilde{X} \to X$ be a birational morphism between regular projective varieties defined over $K$. Let $L$ be a big and nef $\mathbb Q$-divisor on $X$. Then we have
\[
a(K, \widetilde{X}, \beta^*L) = a(K, X, L).
\]
\end{prop}

\begin{proof}
As explained in \cite[Claim 2.10.4]{Kollar13}, $X$ has only terminal singularities. Thus, our assertion follows from the proof of \cite[Proposition 4.1.3]{Tani26}
\end{proof}

\begin{rema}
Note that we have
\[
\text{$a(K, X, L) > 0$ if and only if $K_X$ is not pseudo-effective.}
\]
Thus Proposition~\ref{prop:a-invariant} implies that $K_X$ being not pseudo-effective is a birationally invariant property for regular projective varieties. Note that when $X$ is smooth over $K$, this condition is equivalent to $X_{\overline{K}}$ admitting a dominant family of rational curves $C$ such that $K_{X_{\overline{K}}}.C < 0$ by \cite[Theorem 1.6]{Das}.
\end{rema}

\begin{defi}
Let $K$ be a field and $X$ be a projective variety defined over $K$ of dimension $\leq 2$.
Let $L$ be a big and nef $\mathbb Q$-Cartier divisor on $X$.
By a theorem of Lipman, we have a birational projective morphism $\beta : \widetilde{X} \to X$ such that $\widetilde{X}$ is regular. Then we define the Fujita invariant by
\[
a(K, X, L) := a(K, \widetilde{X}, \beta^*L).
\]
This is well-defined by Proposition~\ref{prop:a-invariant}.
\end{defi}

\begin{prop}
\label{prop:rationality}
Let $K$ be a field and $X$ be a regular projective surface defined over $K$ such that $K_X$ is not pseudo-effective. Let $L$ be a big and nef $\mathbb Q$-divisor on $X$. Then $a(K, X, L)$ is rational.
\end{prop}

To prove this proposition, we prepare one lemma:

\begin{lemm}
\label{lemm:pertubation}
Let $X$ be a regular projective surface and $L$ be a big and nef $\mathbb Q$-divisor on $X$.
Then there exists an effective $\mathbb Q$-divisor $L' \sim_{\mathbb Q} L$ such that $(X, L')$ is a terminal pair.
\end{lemm}

\begin{proof}
One may argue as in \cite[Lemma 2.1]{Tani_dP4}.
\end{proof}

\begin{proof}[Proof of Proposition~\ref{prop:rationality}]
Since $K_X$ is not pseudo-effective, we have $$a(K, X, L) > 0.$$
After rescaling, we may assume that $$a = a(K, X, L) \leq 1.$$ By Lemma~\ref{lemm:pertubation}, there exists an effective $\mathbb Q$-divisor $L' \sim_{\mathbb Q} L$ such that $(X, aL')$ is a terminal pair.
Then by \cite[Theorem 1.1]{Tanaka18}, we apply an $(aL' + K_X)$-MMP and we obtain a birational contraction $\phi : X \to X'$. It follows from \cite[Theorem 10.5]{Kollar13} that $X'$ is a regular projective surface. Since $aL' + K_X$ is pseudo-effective, $a\phi_*L' + K_{X'}$ is nef. If $a\phi_*L' + K_{X'} \equiv 0$, then $a$ is rational. So we may assume that $P = a\phi_*L' + K_{X'}$ is non-zero. Since $P$ is not big, we have $P^2 = 0$. On the other hand, since $\phi_*L'$ is big, we have $\phi_*L'.P >0$. This implies that $P.K_{X'} < 0$. By the cone theorem (\cite[Theorem 2.14]{Tanaka18}), we find a curve $C \subset X'$ such that $P.C = 0$ and $K_{X'}.C <0$. This implies that $a$ is a rational number.
\end{proof}

Next we introduce another invariant which plays a central role in Manin's conjecture:

\begin{defi}
Let $K$ be a field and let $X$ be a regular projective variety defined over $K$ such that $K_X$ is not pseudo-effective. Let $L$ be a big and nef $\mathbb Q$-divisor on $X$. Then we define the face associated to $(X, L)$ to be
\[
\mathsf F(K, X, L) = \Nef_1(X) \cap \{ \alpha \in N_1(X) \,|\, (a(K, X, L)L + K_X).\alpha = 0\}.
\]
This is a supported face in the sense of \cite[Definition 3.1.2]{Tani26}.
Then we define the $b$-invariant as
\[
b(K, X, L) = \dim \, \langle \mathsf F(K, X, L)  \rangle,
\]
where $\langle \mathsf F(K, X, L)  \rangle$ is the $\mathbb R$-subspace spanned by $\mathsf F(K, X, L) \subset N_1(X)$.
\end{defi}

The following proposition is analogous to \cite[Proposition 2.10]{HTT15}:

\begin{prop}
\label{prop:b-invariant}
Let $\beta : \widetilde{X} \to X$ be a birational morphism between regular projective varieties defined over $K$. Let $L$ be a big and nef $\mathbb Q$-divisor on $X$. Then we have
\[
b(K, \widetilde{X}, \beta^*L) = b(K, X, L).
\]
\end{prop}

\begin{proof}
As mentioned before, $X$ has only terminal singularities, so one may argue as in \cite[Proposition 4.1.16]{Tani26}.
\end{proof}

This leads to the following definition:

\begin{defi}
Let $K$ be a field and $X$ be a projective variety defined over $K$ of dimension $\le 2$.
Let $L$ be a big and nef $\mathbb Q$-Cartier divisor on $X$.
We have a birational projective morphism $\beta : \widetilde{X} \to X$ such that $\widetilde{X}$ is regular. We assume that $K_{\widetilde{X}}$ is not pseudo-effective. Then we define the $b$-invariant by
\[
b(K, X, L) := b(K, \widetilde{X}, \beta^*L).
\]
This is well-defined by Proposition~\ref{prop:b-invariant}.
\end{defi}

\begin{defi}
Let $K$ be a field and $f : Y \to X$ be a dominant generically finite morphism between regular projective varieties defined over $K$. Assume that both $K_X$ and  $K_Y$ are not pseudo-effective.
Let $L$ be a big and nef $\mathbb Q$-divisor on $X$. We say $f$ is an $a$-cover if $a(K, X, L) = a(K, Y, f^*L)$. Assume that $f$ is an $a$-cover. We say $f$ is face contracting if the induced map
\[
f_* : \mathsf F(K, Y, f^*L) \to \mathsf F(K, X, L)
\]
is well-defined and not injective.
\end{defi}

\begin{rema}
Being an $a$-cover itself does not guarantee that 
\[
f_* : \mathsf F(K, Y, f^*L) \to \mathsf F(K, X, L)
\]
is well-defined. This is true that when $X$ is globally $F$-regular. See Proposition~\ref{prop:globalFregular}.
\end{rema}

\subsection{Geometric Manin's conjecture}

In this section, let $k$ be a perfect field of characteristic $p$. Following \cite[Section 4]{LT26}, we introduce the following definition:

\begin{defi}[{\cite[Definition 4.1]{LT26}}]
Let $B$ be a smooth geometrically integral projective curve defined over $k$. A morphism $\pi : \mathcal X \to B$ is a good Fano fibration if the following properties hold:
\begin{itemize}
\item $\mathcal X$ is a geometrically normal and geometrically integral projective variety defined over $k$ such that $\mathcal X$ is lci and has only geometrically factorial terminal singularities;
\item $\pi$ is flat and $\mathcal O_B \cong \pi_*\mathcal O_{\mathcal X}$;
\item the generic fiber $\mathcal X_\eta$ is a smooth geometrically integral Fano variety which is geometrically globally $F$-regular in the sense of \cite[Definition 3.1]{SS10};
\item the cone of effective divisors for the generic fiber $\mathcal X_\eta$ is finitely generated; and
\item $\pi$ admits a section.
\end{itemize}
\end{defi}

\begin{rema}
Let $X$ be a smooth del Pezzo surface over $K(B)$. Then it is well-known that the cone of effective divisors is finitely generated.

On the other hand, it follows from \cite[Example 5.5]{Hara} that a geometrically integral smooth del Pezzo surface $X$ is geometrically globally $F$-regular when
\[
\begin{cases}
\mathrm{char} k \geq 2 & \text{ if $(-K_X)^2\geq 4$}\\
\mathrm{char} k \geq 3 & \text{ if $(-K_X)^2 = 3$}\\
\mathrm{char} k \geq 5 & \text{ if $(-K_X)^2 = 2$}\\
\mathrm{char} k \geq 7 & \text{ if $(-K_X)^2 = 1$}.
\end{cases}
\]
Also we should note that when $H^0(\mathcal X_\eta, \mathcal O) = K(B)$, global $F$-regularity and geometric global $F$-regularity are equivalent by \cite[Corollary 2.8]{GLPSTZ}.
\end{rema}
For each class $\alpha \in N_1(\mathcal X)_{\mathbb Z}$ of a section, we denote the space of sections of the class $\alpha$ by
\[
\mathrm{Sec}(\mathcal X/B, \alpha).
\]

One reason why being globally $F$-regular is helpful is the following proposition which is communicated to the author by Brian Lehmann:

\begin{prop}[{\cite[Proposition 6.8]{BMPSTWW}}]
\label{prop:globalFregular}
Let $X$ be a regular projective variety defined over the function field $K(B)$ and $L$ be a big and nef $\mathbb Q$-divisor on $X$. Let $f : Y \to X$ be a dominant and generically finite morphism from a regular projective variety. Assume that $X$ is globally $F$-regular. Then we have
\[
a(K, Y, f^*L) \leq a(K, X, L).
\]
\end{prop}

\begin{proof}
It follows from \cite[Lemma 6.14]{BMPSTWW} that $X$ is globally $+$-regular in the sense of \cite[Definition 6.1]{BMPSTWW}. It follows from the proof of \cite[Corollary 4.13 and Proposition 6.8]{BMPSTWW} that the relative canonical class $K_{Y/X}$ is effective. Thus we conclude that
\[
a(K, X, L)f^*L + K_Y \sim a(K, X, L)f^*L + f^*K_X + K_{Y/X}
\]
is pseudo-effective. Thus our assertion follows.

\end{proof}

Note that this proposition fails without the assumption of global $F$-regularity. See \cite[Examples 1.13 and 1.14]{BLRT21}.

\subsubsection{Numerical classes}

Let $\pi : \mathcal X \to B$ be a good Fano fibration.
We define 
\[
V_{\pi} = \{ \alpha \in N_1(\mathcal X) \, | \, \mathcal X_{\overline{b}}.\alpha = 0\},
\]
where $\mathcal X_{\overline{b}}$ is a general geometric fiber. Then we have natural inclusions
\[
N_1(\mathcal X_\eta) \subset V_{\pi} \subset N_1(\mathcal X).
\]
It follows from \cite[Lemma 5.2]{LRT26} and \cite[Lemma 4.4]{LT26} that we have
\[
\Nef_1(\mathcal X_\eta) = V_\pi \cap \Nef_1(\mathcal X).
\]
Note that \cite[Lemma 4.4]{LT26} holds under the assumption that the cone of effective divisors is finitely generated.
We define
\[
\Nef_1(\mathcal X)_{\mathrm{vert}, \mathbb Z} = \Nef_1(\mathcal X_\eta) \cap V_{\pi, \mathbb Z}.
\]

Let $\sigma : B \to \mathcal X$ be a section and let $b \in B$ be a closed point such that the fiber $\mathcal X_{b}$ is not smooth over $k(b)$. Since $\mathcal X$ is factorial and $\mathcal X_{\overline{b}}.\sigma(B) = 1$, $\sigma : B \to \mathcal X$ intersects with a unique component of $\mathcal X_{b}$ which is geometrically integral over $k(b)$ and has multiplicity one in $\mathcal X_b$.
This observation leads to the following definition:

\begin{defi}[{\cite[Definition 4.6]{LT26}}]
Let $\pi : \mathcal X \to B$ be a good Fano fibration.
An intersection profile $\lambda$ consists of a choice of one geometrically integral component with multiplicity one in each closed fiber of $\pi$. The finite set of all possible intersection profiles is denoted by $\Lambda$.
\end{defi}

We define
\[
N_1(\mathcal X)_{\mathrm{sec}} =\{ \alpha \in N_1(\mathcal X) \,| \, \mathcal X_{\overline{b}}.\alpha = 1\}.
\]
This is an affine space under $V_{\pi}$. Next for an intersection profile $\lambda$, we define
\[
N_1(\mathcal X)_{\lambda}  =\{ \alpha \in N_1(\mathcal X)_{\mathrm{sec}} \, | \, \text{$\alpha$ satisfies the intersection profile specified by $\lambda$} \}.
\]
Then this is an affine space under $N_1(\mathcal X_\eta)$.

We are mainly interested in nef classes of sections. To this end, we introduce the following definitions:

\begin{defi}[{\cite[Definition 4.7]{LT26}}]
Let $\mathsf S_{\mathcal X/B} \subset N_1(\mathcal X)_{\mathrm{sec}}$ be the convex hull of the set of nef integral curve classes in $N_1(\mathcal X)_{\mathrm{sec}}$.

Let $\mathsf S_\lambda \subset N_1(\mathcal X)_{\lambda}$ be the convex hull of the set of nef integral classes in $N_1(\mathcal X)_{\lambda}$.
\end{defi}

Note that $\mathsf S_{\lambda, \mathbb Z}$ is a module under the action of a monoid $\Nef_1(\mathcal X)_{\mathrm{vert}, \mathbb Z}$. \cite[Conjecture 4.9]{LT26} predicts that $\mathsf S_\lambda \subset N_1(\mathcal X)_{\lambda}$ is a rational polyhedral convex set whose recession cone is $\Nef_1(\mathcal X_\eta)$.

\subsubsection{Exceptional sets}

First we record the following lemma:
\begin{lemm}
\label{lemm:geometricallyreduced}
Let $X$ be a geometrically irreducible regular variety over a field $K$.
If $X$ is not geometrically reduced, then $X(K) = \emptyset$.
\end{lemm}
\begin{proof}
Suppose that we have a $K$-rational point $x \in X(K)$.
Then $X \to \Spec \, K$ is smooth at $x$ by \cite[07EJ and 07VH]{stacks}.
Thus $X \to \Spec \, K$ is smooth on a Zariski dense open $X^\circ \subset X$.
It follows from \cite[056V]{stacks} that it is geometrically reduced, a contradiction.
\end{proof}

In Manin's conjecture, it is crucial to exclude the contribution of an exceptional set from the counting function. The conjectural formulation of exceptional sets evolved over a series of works \cite{LT16}, \cite{Sen17b}, \cite{LT17}, \cite{LST18}, and \cite{LRT26}. Here we recall its definition from \cite[Definition 4.10]{LT26} with minor modifications:

\begin{defi}
\label{defi:exceptionalmaps}
Let $\pi : \mathcal X \to B$ be a good Fano fibration. Suppose that $\mathcal Y \to B$ is a regular projective $B$-variety such that $\mathcal Y_\eta$ is geometrically integral and regular. Assuming resolutions of singularities, we only need to consider such a situation because of Lemma~\ref{lemm:geometricallyreduced}.

We say a $B$-morphism $f : \mathcal Y \to \mathcal X$ is a thin morphism if it is generically finite to the image, but not birational to $\mathcal X$.

We say a thin $B$-morphism $f : \mathcal Y \to \mathcal X$ is an $a$-cover if $$a(K, \mathcal Y_\eta, -f^*K_{\mathcal X/B}|_{\mathcal Y_\eta}) = a(K, \mathcal X_\eta, -K_{\mathcal X/B}|_{\mathcal X_\eta}).$$

We say a thin $B$-morphism $f : \mathcal Y \to \mathcal X$ is an exceptional map if either
\begin{itemize}
\item $f$ is non-dominant and $a(K, \mathcal Y_\eta, -f^*K_{\mathcal X/B}|_{\mathcal Y_\eta}) \geq 1$;
\item $f$ is dominant and $a(K, \mathcal Y_\eta, -f^*K_{\mathcal X/B}|_{\mathcal Y_\eta}) > 1$;
\item $f$ is an $a$-cover and $\kappa(-f^*K_{\mathcal X/B}|_{\mathcal Y_\eta} + K_{\mathcal Y_\eta}) > 0$;
\item $f$ is an $a$-cover, $\kappa(-f^*K_{\mathcal X/B}|_{\mathcal Y_\eta} + K_{\mathcal Y_\eta}) = 0$, and the separable part of $f_{\eta} : \mathcal Y_{\eta} \to \mathcal X_{\eta}$ is not a geometrically Galois cover; or
\item $f$ is an $a$-cover, $\kappa(-f^*K_{\mathcal X/B}|_{\mathcal Y_\eta} + K_{\mathcal Y_\eta}) = 0$, the separable part of $f_{\eta} : \mathcal Y_{\eta} \to \mathcal X_{\eta}$ is a geometrically Galois cover, and $f_\eta$ is face contracting.
\end{itemize}
Here we insist that any Galois cover is non-trivial.
\end{defi}

The following definition was originally from \cite{LT17}:

\begin{defi}
Let $\pi : \mathcal X \to B$ be a good Fano fibration. For a numerical class $\alpha \in \mathsf S_{\mathcal X/B, \mathbb Z}$, an irreducible component $M$ of $\Sec(\mathcal X/B, \alpha)$ is an exceptional component if there exists an exceptional map $f : \mathcal Y \to \mathcal X$ and a component $N$ of $\Sec(\mathcal Y/B)$ such that $f$ induces a dominant morphism
\[
f_* : N \to M.
\]

A component $M$ is a Manin component if it is not an exceptional component.
\end{defi}

\subsubsection{Geometric Manin's conjecture}

Finally we come to geometric Manin's conjecture which was formulated in a series of works \cite{LT17}, \cite{LRT26}, and \cite{LT26}. First of all we expect that every Manin component of a sufficiently positive class parametrizes relatively free sections:
\begin{conj}[{\cite[Conjecture 4.13]{LT26}}]
\label{conj:freesection}
Let $\pi : \mathcal X \to B$ be a good Fano fibration as before. We fix an intersection profile $\lambda$ for $\pi$. Then there exists $\alpha_0 \in \mathsf S_{\lambda, \mathbb Z}$ such that every Manin component $M_\alpha$ of a class $\alpha \in \alpha_0 + \Nef(\mathcal X)_{\mathrm{vert}, \mathbb Z}$ generically parametrizes a relatively free section.
\end{conj}

Next the following conjecture enables us to count the number of Manin components:

\begin{conj}[{\cite[Conjecture 4.14]{LT26}}]
\label{conj:GMC}
Let $\pi, \lambda$ be as in Conjecture~\ref{conj:freesection}. Then there exists $\alpha_0 \in \mathsf S_{\lambda, \mathbb Z}$ such that every algebraic equivalence class of sections in $\alpha_0 + \Nef(\mathcal X)_{\mathrm{vert}, \mathbb Z}$ is represented by exactly one Manin component.
\end{conj}

One might expect that the number of algebraic equivalence classes representing one numerical class is given by the size of the Brauer group $\mathrm{Br}(\mathcal X)$. See \cite[Remark 4.13]{LRT26} for more discussions.
\subsection{Manin's conjecture over global function fields}

Let $k = \mathbb F_q$ be a finite field and $B$ be a smooth geometrically integral projective curve defined over $k$ with function field $K(B)$. Let $\pi : \mathcal X \to B$ be a good Fano fibration.
Our goal is to count the set of rational points:
\[
\mathcal X_\eta(K(B)).
\]
To this end, we first discuss how to set up the correct counting function.
\begin{defi}
We define the minimum degree by
\[
m(\pi) := \min\{\deg( -\sigma^*K_{\mathcal X/B}) \, | \, [\sigma : B \to \mathcal X] \in \Sec(\mathcal X/B)\}.
\]
This is well-defined because of Proposition~\ref{prop:northcott}.

Next we define the index by
\[
r(\pi) = \min\{-K_{\mathcal X/B}.\alpha \, | \, \alpha \in N_1(\mathcal X)_{\mathbb Z}, \mathcal X_{\overline{b}}.\alpha = 0, -K_{\mathcal X/B}.\alpha > 0\},
\]
where $\mathcal X_{\overline{b}}$ is the class of a general geometric fiber.
Note that for any section $\sigma : B \to \mathcal X$, we have
\[
\deg(-\sigma^*K_{\mathcal X/B}) = m(\pi) + r(\pi)d,
\]
for some non-negative integer $d$.

Next let $\lambda$ be an intersection profile for $\pi$. We define the minimal degree with respect to $\lambda$ by
\[
m(\pi, \lambda) := \min\{\deg( -\sigma^*K_{\mathcal X/B}) \, | \, [\sigma] \in \Sec(\mathcal X/B), \text{the intersection profile of $\sigma$ is $\lambda$}\},
\]
and the intersection profile index by
\[
r(\pi)' := \min\{-K_{\mathcal X/B}.\alpha \, | \, \alpha \in N_1(\mathcal X_\eta)\cap N_1(\mathcal X)_{\mathbb Z}, -K_{\mathcal X/B}.\alpha > 0\}.
\]
For any section $\sigma$ with intersection profile $\lambda$, we have
\[
\deg(-\sigma^*K_{\mathcal X/B}) = m(\pi, \lambda) + r(\pi)'d,
\]
for some non-negative integer $d$. We also have $r(\pi)\mid r(\pi)'$. See \cite[Definition 5.1]{LT26} for more details.
\end{defi}

Next we introduce the following definition to construct the exceptional set:
\begin{defi}[{\cite[Definition 5.2]{LT26}}]
Let $f : \mathcal Y \to \mathcal X$ be a thin map from a regular projective variety over $k$ such that the generic fiber $\mathcal Y_\eta$ is geometrically integral and regular. We say $f$ is a breaking thin map if either it satisfies the strict inequality
\begin{align*}
&(a(K, \mathcal X_\eta, -K_{\mathcal X/B}|_{\mathcal X_\eta}), b(K, \mathcal X_\eta, -K_{\mathcal X/B}|_{\mathcal X_\eta})) \\
&< (a(K, \mathcal Y_\eta, -f^*K_{\mathcal X/B}|_{\mathcal Y_\eta}), b(K, \mathcal Y_\eta, -f^*K_{\mathcal X/B}|_{\mathcal Y_\eta}))
\end{align*}
in the lexicographic order, or the equality holds and $f$ is an exceptional map.
\end{defi}

Motivated by \cite[Section 5]{LST18}, we define the exceptional set to be
\[
\mathsf Z = \bigcup_f f(\mathcal Y_\eta(K(B))) \subset \mathcal X_\eta(K(B)) = \Sec(\mathcal X/B)(k),
\]
where $f$ runs over all breaking thin maps.
\cite[Conjecture 5.3]{LT26} predicts that this is a thin set in the sense of \cite[Definition 2.1]{LT26}.

Finally we define the counting function:
\begin{defi}[{\cite[Definition 5.4]{LT26}}]
\label{defi:stand}
The standard counting function $N_{\mathrm{stand}}(\pi, d)$ is defined, for any non-negative integer $d$, by, 
\[
N_{\mathrm{stand}}(\pi, d) = \#\{ [\sigma]\in \Sec(\mathcal X/B)(k) \setminus \mathsf Z \, | \, \deg(-\sigma^*K_{\mathcal X/B}) \leq m(\pi) + r(\pi)d\}.
\]
\end{defi}

Here we state a provisional version of Manin's conjecture over global function fields, which is analogous to a version over number fields developed in a series of works \cite{FMT, BM, Peyre, BT, Peyre03, Peyre17, LST18, LS24}:

\begin{pconj}[{\cite[Provisional Conjecture 5.10]{LT26}}]
\label{pconj:standard}
Let $\pi : \mathcal X \to B$ be a good Fano fibration. Suppose that $\mathcal X_\eta(K(B))$ is not thin.
Then
\[
N_{\mathrm{stand}}(\pi, d)\sim(1-q^{-r(\pi)})^{-1}\alpha(\mathcal X_\eta)\beta(\mathcal X_\eta)\tau_{-K_{\mathcal X/B}}(\mathcal X)q^{r(\pi)d}(dr(\pi))^{\rho(\mathcal X_\eta)-1},
\]
as $d \to \infty$, where $\alpha(\mathcal X_\eta)$ is the alpha constant for $\Nef_1(\mathcal X_\eta)$, $\beta(\mathcal X_\eta)$ is the beta constant for $\mathcal X_\eta$, $\tau_{-K_{\mathcal X/B}}(\mathcal X)$ is the Tamagawa number, and $\rho(\mathcal X_\eta)$ is the Picard rank of $\mathcal X_\eta$. The invariants $\alpha(\mathcal X_\eta), \beta(\mathcal X_\eta), \tau_{-K_{\mathcal X/B}}(\mathcal X)$ are introduced in \cite{Peyre}, \cite{BT}, and \cite{LS24}. See \cite[Definitions 5.5, 5.6, and 5.9]{LT26} for the definitions.
\end{pconj}

\begin{rema}
We expect that when $r(\pi) = r(\pi)'$, Provisional Conjecture~\ref{pconj:standard} holds. However, when this property fails, there are subtle lattice issues. This is a reason why Provisional Conjecture~\ref{pconj:standard} is provisional. See \cite[Remark 5.11]{LT26} for more details.
\end{rema}

\subsubsection{All height approach}

Let $\pi : \mathcal X \to B$ be a good Fano fibration. For each algebraic class $\alpha$ sitting in $\mathsf S_{\mathcal X/B}$, we consider its Manin component $M_\alpha$,
and we are interested in the asymptotic formula for
\[
\#M_\alpha(k),
\]
as $-K_{\mathcal X/B}.\alpha \to \infty$.

Recall that we constructed the exceptional set
\[
\mathsf Z \subset \Sec(\mathcal X/B)(k).
\]
\cite[Conjecture 5.13]{LT26} predicts that $\mathsf Z$ is properly constructible in the sense of \cite[Definition 5.12]{LT26}, so we assume this property.
This means that there are finitely many thin $B$-maps $f_i  : \mathcal Y_i \to \mathcal X$ from geometrically integral projective $B$-varieties $\mathcal Y_i \to B$ such that 
\[
\mathsf Z = \bigcup_i f_i(\mathcal Y_{i, \eta}(K(B))).
\]
Then it follows from \cite[Proposition 5.14]{LT26} that 
one can find a Zariski open subscheme $M^\circ_\alpha \subset M_\alpha$ such that
\[
M^\circ_\alpha (k) = M_\alpha(k) \setminus \mathsf Z.
\]

Let $\lambda \in \Lambda$ be an intersection profile for $\pi$. Let $\ell_\lambda: \mathsf S_\lambda \to \mathbb R_{\geq 0}$ be the rational piecewise linear function which measures the distance to the relative boundary of $\mathsf S_\lambda$.
The following conjecture was originally predicted by David Bourqui and Emmanuel Peyre (\cite{Bourqui13, Peyre21}) and was subsequently revised in \cite{LT26}:

\begin{conj}[{\cite[Conjecture 5.16]{LT26}}]
\label{conj:allheight}
There exists $\delta > 0$ such that
\[
\#M_{\alpha}^\circ(k) = c(\mathcal X, \lambda)q^{-K_{\mathcal X/B}.\alpha + n(1-g(B))} + O(q^{-K_{\mathcal X/B}.\alpha - \delta \ell_\lambda(\alpha)}),
\]
as $\ell_\lambda(\alpha) \to \infty$ where $n = \dim\, \mathcal X_\eta$ and $c(\mathcal X, \lambda)$ is the constant defined in \cite[Conjecture 5.17]{LT26}.
\end{conj}

We assume that $r(\pi) = r(\pi)'$.
To relate Provisional Conjecture~\ref{pconj:standard} and Conjecture~\ref{conj:allheight}, \cite{LT26} also introduces the following counting function:
\[
N_{\mathrm{Manin}}(\pi, d) := \sum_{\lambda \in \Lambda} \sum_{\substack{\alpha \in \mathsf S_{\lambda, \mathbb Z}\\ -K_{\mathcal X/B}.\alpha \leq m(\pi) + r(\pi)d}} \sum_{M_\alpha} \#M_\alpha^\circ(k),
\]
where $M_\alpha$ runs over all Manin components associated to the numerical class $\alpha$.
\cite{LT26} assumes that the difference between $N_{\mathrm{stand}}(\pi, d)$ and $N_{\mathrm{Manin}}(\pi, d)$ is asymptotically negligible, and also assumes various conjectures including Conjectures~\ref{conj:freesection}, \ref{conj:GMC}, and \ref{conj:allheight} (\cite[Assumption 5.19]{LT26}). Under these assumptions, \cite{LT26} shows that Provisional Conjecture~\ref{pconj:standard} follows.
%In this paper, we analyze the relation between $N_{\mathrm{stand}}(\pi, d)$ and $N_{\mathrm{Manin}}(\pi, d)$ for del Pezzo fibrations.

\section{Exceptional sets for del Pezzo surfaces}
\label{sec:exceptional}

In this section, we classify exceptional maps in the sense of Definition~\ref{defi:exceptionalmaps} for smooth del Pezzo surfaces over global function fields.

Let $k$ be a perfect field and $B$ be a smooth geometrically integral projective curve defined over $k$.
Let $X$ be a smooth geometrically integral and geometrically globally $F$-regular del Pezzo surface defined over $K(B)$.
Let $\pi : \mathcal X \to B$ be a del Pezzo fibration whose generic fiber is isomorphic to $X$.
We classify $f_\eta : \mathcal Y_\eta \to X$ when $f : \mathcal Y \to \mathcal X$ is an exceptional map.

\subsection{Curves}

First we consider $\mathcal Y_\eta$ when $\mathcal Y_\eta$ is a geometrically integral regular projective curve defined over $K(B)$.

\begin{prop}
Let $f_\eta : \mathcal Y_\eta \to  X$ be a morphism from a geometrically integral regular projective curve $\mathcal Y_\eta$ defined over $K(B)$ such that $\mathcal Y_\eta(K(B)) \neq \emptyset$.
\begin{itemize}
\item When $a(K(B), \mathcal Y_\eta, -f_\eta^*K_X) > 1$, we have $\deg(-f^*_\eta K_X) = 1$ and $\mathcal Y_\eta \cong \mathbb P^1_{K(B)}$.
\item When $a(K(B), \mathcal Y_\eta, -f_\eta^*K_X) = 1$, we have $\deg(-f^*_\eta K_X) = 2$ and $\mathcal Y_\eta \cong \mathbb P^1_{K(B)}$.
\end{itemize}
\end{prop}

\begin{proof}
This follows from Example~\ref{exam:curves}.
\end{proof}

Next we assume that $K$ is an algebraically closed field and $X$ is a smooth del Pezzo surface defined over $K$. The space of rational curves on $X$ was studied in \cite{BLRT21}. First we have the following statement:

\begin{theo}[{\cite[Theorems 1.9 and 1.12]{BLRT21}}]
\label{theo:BLRT23}
Let $K$ be an algebraically closed field and $X$ be a smooth del Pezzo surface defined over $K$.
Let $M$ be a dominant component of $\overline{M}_{0,0}(X)$ generically parametrizing stable maps with an irreducible domain. Then $M$ has expected dimension. In particular, any anticanonical line is rigid and anticanonical conics deform in dimension $1$.
\end{theo}

Finally we classify low degree rational curves:

\begin{lemm}[{\cite[Lemma 3.3]{BLRT21}}]
Let $K$ be an algebraically closed field and $X$ be a smooth del Pezzo surface defined over $K$.
Let $C \subset X$ be a rational curve such that $-K_X.C = 1$. Then either
\begin{enumerate}
\item $C$ is a $(-1)$-curve; or
\item $(-K_X)^2 = 1$ and $C$ is a member of $|-K_X|$.
\end{enumerate}
\end{lemm}

\begin{lemm}[{\cite[Lemma 3.4]{BLRT21}}]
Let $K$ be an algebraically closed field and $X$ be a smooth del Pezzo surface defined over $K$.
Let $C \subset X$ be a rational curve such that $-K_X.C = 2$. Then either
\begin{enumerate}
\item $C$ is smooth and a member of a conic fibration;
\item $(-K_X)^2 = 2$ and $C$ is a member of $|-K_X|$;
\item $(-K_X)^2 = 1$ and there is a birational contraction $\beta : X \to X'$ to a del Pezzo surface of degree $2$ such that $C$ is a member of $|-\beta^*K_{X'}|$; or
\item $(-K_X)^2 = 1$ and $C$ is a member of $|-2K_{X}|$.
\end{enumerate}
\end{lemm}

\subsection{Surfaces}

Next we classify $\mathcal Y_\eta$ when $\mathcal Y_\eta$ is a geometrically regular projective surface.

\begin{prop}
\label{prop:MMPforregular}
Let $X$ be a geometrically integral and globally $F$-regular smooth del Pezzo surface defined over $K(B)$. Let $f_\eta : \mathcal Y_\eta \to X$ be a dominant generically finite morphism from a geometrically integral and regular projective surface defined over $K(B)$. Then we have
\[
a(K(B), \mathcal Y_\eta, -f^*_\eta K_X) \leq a(K(B), X, -K_X) = 1.
\]
\end{prop}

\begin{proof}
Even thought this follows from Proposition~\ref{prop:globalFregular}, we give a direct proof as we use this proof later.
Suppose that $a = a(K(B), \mathcal Y_\eta, -f^*_\eta K_X) >1$.
First we assume that $-af^*_\eta K_X + K_{\mathcal Y_\eta}$ has Iitaka dimension $1$.
We apply \cite[Theorem 10.5]{Kollar13} and we run a minimal model program with respect to $-af^*_\eta K_X + K_{\mathcal Y_\eta}$. We obtain a minimal model $\phi : \mathcal Y_\eta  \to Y'$ to a regular surface $Y'$ such that $-a\phi_*f^*_\eta K_X + K_{Y'}$ is nef. Let $\phi_0 : \mathcal Y_\eta \to Y_1$ be the first step of this MMP, and let $E$ be an exceptional divisor. The proof of \cite[Theorem 10.5]{Kollar13} shows that
$
-f^*_\eta K_X.E
$
 is a multiple of $-K_{\mathcal Y_\eta}.E$. Since $a \geq 1$, we conclude that $
-f^*_\eta K_X.E=0.
$
Inductively we conclude that $-\phi^*\phi_*f^*_\eta K_X = -f^*_\eta K_X$.
In particular, $-\phi_*f^*_\eta K_X$ is Cartier.
By \cite[Theorem 1.1]{Tanaka20}, $P = -a\phi_*f^*_\eta K_X + K_{Y'}$ is semi-ample, and let $F$ be the geometric general fiber for the semi-ample fibration of $P$.
Then since such a semi-ample fibration is an algebraic fiber space, the arithmetic genus of $F$ is non-negative. Since we have $-K_{Y'}.F > 0$ and $F^2 = 0$, we conclude that $-K_{Y'}.F = 2$.
On the other hand, we have $a = (-K_{Y'}.F)/(-\phi_*f^*_\eta K_X.F)$.  To have $a > 1$, we need $-\phi_*f^*_\eta K_X.F = 1$. However, this contradicts Theorem~\ref{theo:BLRT23}.

Next assume that  $-af^*_\eta K_X + K_{\mathcal Y_\eta}$ has Iitaka dimension $0$.
Again we apply the MMP with respect to $-af^*_\eta K_X + K_{\mathcal Y_\eta}$ and obtain a minimal model $\phi : \mathcal Y_\eta  \to Y'$ to a regular surface $Y'$ such that $-a\phi_*f^*_\eta K_X + K_{Y'} \sim_{\mathbb Q} 0$. We also have $-\phi^*\phi_*f^*_\eta K_X = -f^*_\eta K_X$.
Thus $f_\eta : \mathcal Y_\eta \to X$ factors through $f' : Y' \to X$.
Let $Y' \to \widetilde{Y} \to X$ be the Stein factorization with $\beta : Y' \to \widetilde{Y}$ and $\widetilde{f} : \widetilde{Y} \to X$. Since we have
\[
K_{Y'} - \beta^*K_{\widetilde{Y}} + \beta^*(K_{\widetilde{Y}} - a\widetilde{f}^*K_X) \sim_{\mathbb Q} 0,
\]
it follows from the negativity lemma that $K_{Y'} - \beta^*K_{\widetilde{Y}} = 0$.
Also by arguing as in the proof of Proposition~\ref{prop:globalFregular}, we conclude that $K_{\widetilde{Y}} - \widetilde{f}^*K_X$ is linearly equivalent to an effective divisor.
This contradicts $a > 1$. Thus our assertion follows.
\end{proof}

Next we classify $\mathcal Y_\eta$ such that 
\[
a(K(B), \mathcal Y_\eta, -f^*_\eta K_X) = a(K(B), X, -K_X).
\]

\begin{prop}
\label{prop:nonrigidfibration}
Let $X$ be a geometrically integral smooth del Pezzo surface defined over $K(B)$. Let $f_\eta : \mathcal Y_\eta \to X$ be a dominant generically finite morphism from a geometrically integral and regular projective surface defined over $K(B)$ such that
\[
a(K(B), \mathcal Y_\eta, -f^*_\eta K_X) = a(K(B), X, -K_X) = 1,
\]
and $-f_\eta^*K_X + K_{\mathcal Y_\eta}$ has Iitaka dimension $1$.

Let $\psi : \mathcal Y_\eta \to C$ be the canonical model of $-f_\eta^*K_X + K_{\mathcal Y_\eta}$
and $F$ be a geometric general fiber.
Then $f_\eta|_F : F \to X_{\overline{K(B)}}$ is birational to an anticanonical conic.
\end{prop}

\begin{proof}
We freely use the notation established in the proof of Proposition~\ref{prop:MMPforregular}.
We must have $-\phi_*f^*_\eta K_X.F = 2$. It follows from Theorem~\ref{theo:BLRT23} that $F$ must be integral, and $F$ is birational to an anticanonical conic in $X_{\overline{K(B)}}$.
\end{proof}

\begin{prop}
\label{prop:norigid}
Let $X$ be a geometrically integral and geometrically globally $F$-regular smooth del Pezzo surface defined over $K(B)$. Then there is no dominant generically finite morphism $f_\eta : \mathcal Y_\eta \to X$ from a geometrically integral and regular projective surface defined over $K(B)$ such that
$\deg f_\eta \geq 2$, 
\[
a(K(B), \mathcal Y_\eta, -f^*_\eta K_X) = a(K(B), X, -K_X) = 1,
\]
and $-f_\eta^*K_X + K_Y$ has Iitaka dimension $0$.
\end{prop}

\begin{proof}
We freely use the notation established in the proof of Proposition~\ref{prop:MMPforregular}.
We have 
\[
K_{Y'} =  \beta^*K_{\widetilde{Y}} \sim_{\mathbb Q} f^*K_X.
\]
In particular, $\widetilde{Y}$ has only canonical singularities. We claim that $\widetilde{Y}$ is geometrically normal. Indeed, since $X$ is geometrically globally $F$-regular, this assertion follows from the proof of Proposition~\ref{prop:globalFregular} and \cite[Theorem 1.1]{PW22}.
Thus it follows from \cite[Proposition 2.11]{BM24} that $\widetilde{Y}$ is a geometrically integral del Pezzo surface with only geometrically canonical singularities. Since $(-K_{\widetilde{Y}})^2 = \deg f_\eta (-K_X)^2$, the N\'eron-Severi rank of $\widetilde{Y}_{\overline{K(B)}}$ is smaller than the N\'eron-Severi rank of $X_{\overline{K(B)}}$.
This contradicts the fact that $\widetilde{Y}_{\overline{K(B)}} \to X_{\overline{K(B)}}$ is finite. Thus our assertion follows.
\end{proof}

Finally we come to the main theorem of this section:

\begin{theo}
\label{theo:exceptional}
Let $X$ be a geometrically integral and geometrically globally $F$-regular smooth del Pezzo surface defined over $K(B)$. 
When $X$ has Picard rank $\geq 2$, the exceptional set $\mathsf Z$ consists of rational points on $-K_X$-lines. When $X$ has Picard rank $= 1$, the exceptional set $\mathsf Z$ consists of rational points on $-K_X$-lines and conics.

\end{theo}

\begin{proof}
This follows from Proposition~\ref{prop:norigid}.

\end{proof}

\section{Breaking curves on surfaces}

Let $k$ be an algebraically closed field and $B$ be a smooth projective curve defined over $k$. The following conjecture is quite useful to prove geometric Manin's conjecture for examples:

\begin{conj}
Let $\pi : \mathcal X \to B$ be a good Fano fibration. Then there exists a constant $\mathsf Q(\mathcal X) > 0$ such that the following holds: suppose that $\sigma: B \to \mathcal X$ is a relatively free section such that $\deg(-\sigma^*K_{\mathcal X/B}) \geq \mathsf Q(\mathcal X)$. Then $\sigma : B \to X$ deforms, as a stable map, to a union of a relatively free section with a $\pi$-vertical free rational curve.
\end{conj}

\cite{LT19, LT21} studied this conjecture when $\mathcal X$ is a del Pezzo fibration and $k$ is an algebraically closed field of characteristic $0$.
In this section, we establish this conjecture when $\mathcal X$ is a surface and $k$ is an algebraically closed field of positive characteristic. We closely follow the exposition of \cite[Section 4]{LT21}.
First we record the following lemma:

\begin{lemm}[{\cite[Lemma 4.3]{LT19}}]
\label{lemm:4.3}
Let $\pi : Y \to B$ be a morphism from a smooth projective surface such that the generic fiber is isomorphic to $\mathbb P^1_{K(B)}$. Let $F$ be a singular fiber with a component $E_1$ which is a $(-1)$-curve with multiplicity $1$. Then there is another $(-1)$-curve in the fiber $F$.
\end{lemm}

\begin{proof}
The proof of \cite[Lemma 4.3]{LT19} applies without any modification.
\end{proof}

\begin{coro}[{\cite[Corollary 4.3]{LT21}}]
\label{coro:birationalcontraction}
Let $\pi : Y \to B$ be a morphism from a smooth projective surface such that the generic fiber is isomorphic to $\mathbb P^1_{K(B)}$. Let $\sigma: B \to Y$ be a movable section and $C$ be its image. Then there is a birational morphism $\phi : Y \to \mathbb F$ to a ruled smooth surface, which is an isomorphism in a neighborhood of $C$. Moreover, we have
\[
\deg(-\sigma^*K_{Y/B}) \geq -\mathrm{neg}(\mathbb F/B, -K_{\mathbb F/B})\geq -g(B).
\]
\end{coro}

\begin{proof}
The same proof of \cite[Corollary 4.3]{LT21} applies. We include it for completeness.
Every reducible fiber admits a $(-1)$-curve. If a $(-1)$-curve $E$ meets $C$, then $E$ has multiplicity $1$ in its fiber. By Lemma~\ref{lemm:4.3}, there is another $(-1)$-curve disjoint from $C$. Thus inductively we contract $(-1)$-curves disjoint from $C$ and obtain a birational morphism $\phi : Y\to \mathbb F$ to a ruled surface.

Let $C_0$ be the minimal section of $\mathbb F$. Then we have $\phi_*C \equiv C_0 + kF$ with $k\geq 0$.
Since $C$ is movable, we have $\phi_*C.C_0\geq 0$. Thus we conclude
\[
\deg(-\sigma^*K_{Y/B})  = -K_{\mathbb F/B}.\phi_*C  = (\phi_*C)^2 = \phi_*C.(C_0 + kF)\geq k.
\]
On the other hand, we have $$0 \leq \phi_*C . C_0 = C_0^2 + k = \mathrm{neg}(\mathbb F/B, -K_{\mathbb F/B}) + k.$$ 
Thus the first inequality holds. The second inequality follows from \cite{Nagata}. 
\end{proof}

Here is a movable Bend and Break lemma for surfaces:

\begin{theo}[{\cite[Theorem 4.7]{LT21}}]
Let $\pi : Y \to B$ be a morphism from a smooth projective surface such that the generic fiber is isomorphic to $\mathbb P^1_{K(B)}$. 
Let $\sigma : B \to Y$ be a section such that
\[
\deg(-\sigma^*K_{Y/B}) \geq \max\{2, 2g(B)+1, 4g(B) + 3 -\mathrm{neg}(Y, -K_{Y/B})\}.
\]
Then there is a relatively free section $\sigma_0 : B \to Y$ and a general fiber $F$ such that
\[
\sigma(B) \sim_{\mathrm{alg}} \sigma_0(B) + F.
\]
Moreover, $\sigma$ deforms, as a stable map, to a morphism whose domain has two components such that one is $\sigma_0$ and the other is a rational curve mapping to $F$ birationally.
\end{theo}

\begin{proof}
A similar proof to \cite[Theorem 4.7]{LT21} establishes this. We include it for completeness.
Let $C$ be the image of $\sigma$.
Let $n = -K_{Y/B}.C + 1-g(B)$. Since we have $\deg(N_\sigma) =  -K_{Y/B}.C$, our assumption implies that $\rH^1(B, N_\sigma) = 0$ and $N_\sigma$ is globally generated. In particular $\sigma$ is relatively free. Let $b_1, \cdots, b_n$ be general points on $B$.
Then we have
\[
\rH^0(B, N_\sigma(-b_1 - \cdots -b_n)) = \rH^1(B, N_\sigma(-b_1 - \cdots -b_n)) = 0.
\]
Thus we conclude that $\sigma$ deforms to a section passing through $n$ general points.
In particular, there is a one-dimensional family of deformations of $\sigma$ passing through general points $y_1, \cdots, y_{n-1} \in Y$. By \cite[Lemma 2.11]{LT21}, $\sigma$ degenerates to a stable map with at least one vertical component passing through a general point.
We write
\[
C \sim_{\mathrm{alg}} C_0 + mF + T,
\]
where $C_0$ is a section, $F$ is a general fiber with $m \geq 1$, and $T$ is a vertical effective divisor which does not deform.

Fix a singular fiber $F_0$ and let $T_0$ be the part of $T$ consisting of components of $F_0$.
It follows from \cite[Lemma 1-2-10]{Matsuki02} that either $T_0 = 0$ or there is a component of $F_0$ which has non-vanishing intersection with $T_0$. Since we have $C \sim_{\mathrm{alg}} C_0 + mF + T$, in the latter case, $T_0$ satisfies the intersection pattern of the assumption of \cite[Lemma 4.6]{LT21}. \cite[Lemma 4.6]{LT21} implies that $b = -K_{Y/B}.T > 0$ unless $T = 0$.

First suppose that for every $c \in C_0$, $\rH^1(C_0, N_{C_0/Y}(-c)) = 0$.
Since we have
\[
-K_{Y/B}.C_0 + 1-g(B) = n - 2m -b,
\]
$C_0$ can contain at most $n - 2m -b$ general points, and any fiber $F$ can contain at most $1$ general point. In total, the degeneration must go through $n-1$ general points. This implies that $b = 0$ and $m = 1$. 
Finally since $\rH^1(C_0, N_{C_0/Y}(-c)) = 0$ for every $c \in C_0$, the evaluation map from the universal family is smooth. This implies that $N_{C_0/Y}$ is globally generated.
Thus our assertion follows.

Next we show that $\rH^1(C_0, N_{C_0/Y}(-c)) \neq 0$ for some $c \in C_0$ is impossible under our assumption.
Suppose that this is non-zero. By Clifford's theorem, we have $\dim \rH^0(C_0, N_{C_0/Y}) \leq g(B) + 1$.
Thus we must have $m \geq n -g(B)-2$. This implies that
\begin{align*}
\mathrm{neg}(Y, -K_{Y/B}) &\leq -K_{Y/B}.C_0\\
&= n - 2m -1 + g(B) -b\\
&\leq 3g(B) + 3 -n\\
&\leq K_{Y/B}.C + 4g(B) + 2.
\end{align*}
This contradicts our assumption.
\end{proof}

We state one more proposition from \cite{LT21}:

\begin{prop}[{\cite[Proposition 4.9]{LT21}}]
\label{prop:LT224.9}
Let $\pi : Y \to B$ be a morphism from a smooth projective surface such that the generic fiber is isomorphic to $\mathbb P^1_{K(B)}$. 
Let $\sigma : B \to Y$ be a general member of a dominant family of sections on $Y$ and we denote its image by $C$.
Let $\phi : Y \to \mathbb F$ be the birational morphism to a smooth ruled surface, obtained by applying Corollary~\ref{coro:birationalcontraction} to $Y$ and $\sigma$.

Then we have $C\equiv C_0 + T + \ell F$ where $F$ is a general fiber, $T$ is an effective $\pi$-vertical divisor, $C_0$ is a section on $Y$ satisfying $-K_{Y/B}.C_0 \leq \mathrm{neg}(\mathbb F, -K_{\mathbb F/B})$, and 
\[
\ell = \frac{1}{2}(-K_{Y/B}.C - \mathrm{neg}(\mathbb F, -K_{\mathbb F/B})).
\]

Let $s = -\ell + \max\{4g(B), 2g(B) - \mathrm{neg}(\mathbb F, -K_{\mathbb F/B})\}$.
Then for any $r \geq 0$, there is a unique dominant family of relatively free sections $\sigma_1 : B \to Y$ on $Y$ which satisfy
\[
\sigma_1(B)\equiv C + (s+r)F.
\] 
For any $2r + 1$ general points of $Y$, we can find deformations of $\sigma_1$ passing through these $2r+1$ general points.
\end{prop}

\begin{proof}
The same proof of \cite[Proposition 4.9]{LT21} applies in positive characteristic. We omit the proof.
\end{proof}

\section{Non-dominant families of sections}

In this section, we follow the exposition of \cite[Section 5]{LT21}.
Let $k$ be an algebraically closed field of positive characteristic. Let $B$ be a smooth projective curve defined over $k$ and $\pi : \mathcal X\to B$ be a del Pezzo fibration defined over $k$ such that $-K_{\mathcal X/B}$ is relatively nef.
The goal of this section is to show that a non-dominant family of sections of sufficiently large height
sweeps out a surface $Y \subset \mathcal X$ such that $$a(K(B), Y_\eta, -K_{\mathcal X_\eta}|_{Y_\eta}) \geq a(K(B), \mathcal X_\eta, -K_{\mathcal X_\eta}).$$

We first record the following lemma:

\begin{lemm}
\label{lemm:stratification}
Let $\pi : \mathcal X\to B$ be a del Pezzo fibration. Assume that we have a bounded family $\mathcal Y \to N$ where each fiber $Y$ is an integral surface $Y \subset \mathcal X$ flat over $B$ such that $Y_\eta$ is geometrically integral, and
$$a(K(B), Y_\eta, -K_{\mathcal X_\eta}|_{Y_\eta}) = a(K(B), \mathcal X_\eta, -K_{\mathcal X_\eta}).$$
Then there is a stratification $N = \sqcup N_i$ into locally closed subsets, finite covers $W_i \to N_i$, and families of surfaces $\mathcal S_i \to W_i$ such that 
\begin{enumerate}
\item every fiber of $\mathcal S_i \to W_i$ is a resolution $\widetilde{Y}$ of the corresponding fiber $Y$; and
\item we have a $W_i$-birational contraction $\mathcal S_i \to \mathcal F_i$ whose restriction to each fiber is a $B$-birational contraction $\widetilde{Y} \to \mathbb F_w$ to a ruled surface over $B$.
Moreover every such birational map shows up in the family.
\end{enumerate}
Furthermore, we may assume that the degrees of the terms in the Harder--Narasimhan filtration for the bundle $\mathcal E$ that defines $\mathbb F_w$ are constant for each family.
\end{lemm}

\begin{proof}
We closely follow the proof of \cite[Lemma 5.1]{LT21}.
First note that if a surface $Y \subset \mathcal X$ satisfies $$a(K(B), Y_\eta, -K_{\mathcal X_\eta}|_{Y_\eta}) = a(K(B), \mathcal X_\eta, -K_{\mathcal X_\eta}) = 1,$$ then a resolution $\widetilde{Y} \to Y$ satisfies $g(\widetilde{Y}_\eta) =0$. In particular, $\widetilde{Y} \to B$ is generically smooth and a general fiber is isomorphic to $\mathbb P^1$.

By repeatedly taking base changes and resolutions, and restricting to the smooth locus, we find a stratification $N = \sqcup N_i$, finite covers $W_i \to N_i$, and families $\mathcal Y_i \to W_i$ such that every fiber $\widetilde{Y}$ of the family is a resolution of the corresponding fiber over $N_i$.
We will repeatedly take base changes and finer stratifications of these data, and continue denoting them by $N_i, W_i, \mathcal Y_i$. 

We take further base changes and stratifications so that the monodromy on $N^1(\widetilde{Y}_w)$ is trivial over $W_i$. For any fiber $\widetilde{Y}_w$, we consider components of reducible fibers of $\widetilde{Y}_w \to B$. Using a relative Hilbert scheme argument, after shrinking $W_i$ and $N_i$ if necessary, we obtain a finite collection of effective divisors $D_i$ on $\mathcal Y_i$ such that the intersections of $D_i$ with the fibers $\widetilde{Y}_w$ are components of reducible fibers, and for $i \neq j$ the intersections of $D_i$ and $D_j$ with every fiber are different components.

By the constancy of intersection numbers, if the restriction of $D_i$ to some $\widetilde{Y}_w$ is a $(-1)$-curve, then it is a $(-1)$-curve for every fiber. We apply the relative MMP of $\mathcal Y_{i,  K(W_i)}$ over $B_{K(W_i)}$ and obtain a minimal model $\mathcal F_{i, K(W_i)}$.
After taking a base change, this minimal model is a ruled surface over $K(W_i)$.
Thus after shrinking $W_i$ and $N_i$, and applying Noetherian induction, we obtain a birational contraction $\mathcal Y_i \to \mathcal F_i$.

Finally the last claim follows from \cite[Theorem 2.14]{LT21} which is a consequence of \cite[Theorem 2.3.2]{HL10}.
\end{proof}

As a corollary, we have the following:

\begin{coro}[{\cite[Corollary 5.2]{LT21}}]
\label{coro:LT225.2}
Let $\mathcal X \to B$ be a del Pezzo fibration. Assume that we have a bounded family $\mathcal Y \to N$ where each fiber is a surface $Y \subset \mathcal X$ such that it is flat over $B$, $Y_\eta$ is geometrically integral, and 
$$a(K(B), Y_\eta, -K_{\mathcal X_\eta}|_{Y_\eta}) = a(K(B), \mathcal X_\eta, -K_{\mathcal X_\eta}).$$
Let $N_i, W_i, \mathcal Y_i \to W_i$ be as in Lemma~\ref{lemm:stratification}.
Let $M \subset \mathrm{Sec}(\mathcal X/B)$ be a component. Assume that a sublocus of $M$ parametrizes sections sweeping out a surface $Y$ parametrized by $N_i$. We consider the strict transforms of these sections on a resolution $\widetilde{Y}$ parametrized by $W_i$ and the corresponding birational morphism $\widetilde{Y} \to \mathbb F$ as in Corollary~\ref{coro:birationalcontraction}.
We assume that sections $C_{\mathbb F}$ on $\mathbb F$ obtained in this way satisfy
\[
-K_{\mathbb F/B}.C_{\mathbb F} \geq \mathrm{neg}(\mathbb F, -K_{\mathbb F/B})
+2\max\{4g(B), 2g(B) - \mathrm{neg}(\mathbb F, -K_{\mathbb F/B})\}.
\]
Then for every surface $Y$ parametrized by $N_i$ there is a unique component of $\mathrm{Sec}(\widetilde{Y}/B)$ parametrizing sections of anticanonical degree $-K_{\mathbb F/B}.C_{\mathbb F}$ which have intersection profile compatible with the birational map to $\mathbb F$, and the images of these sections in $\mathcal X$ are parametrized by $M$. In particular, every surface parametrized by $N_i$ is swept out by sections parametrized by $M$.
\end{coro}

\begin{proof}
By using Lemma~\ref{lemm:stratification}, the proof of \cite[Corollary 5.2]{LT21} applies without any modification.
\end{proof}

Before stating the main theorem of this section, we prepare the following lemma:

\begin{lemm}
\label{lemm:genus0}
Let $\pi : Y \to B$ be an algebraic fiber space from a smooth projective surface to a smooth projective curve $B$ such that the generic fiber $Y_\eta$ is geometrically integral.
Suppose that there is a section $\sigma : B \to Y$ of $\pi$ such that
\[
-K_{Y/B}. C  \geq g(B) + 2,
\]
where $C$ is the image of $\sigma$.
Then $Y_\eta$ is isomorphic to $\mathbb P^1_{K(B)}$.
\end{lemm}

\begin{proof}
If the arithmetic genus of $Y_\eta$ is $0$, then it is isomorphic to $\mathbb P^1_{K(B)}$ because it admits a rational point. Thus we may assume that the arithmetic genus of $Y_\eta$ is greater than or equal to $1$. This means that for a general fiber $F$, we have $K_{Y/B}.F \geq 0$.

We apply a relative minimal model program with respect to $K_{Y/B}$ and obtain a relative minimal model $\phi : Y \to Y'$. Let $C' = \phi_*C$. We fix an ample divisor $L$ on $Y'$. Then we have
\[
-K_{Y'/B}. C' = (C')^2 \geq C^2 =  -K_{Y/B}. C \geq g(B) + 2.
\]
Thus deformation theory implies that $C'$ deforms in at least dimension $3$,
so by Bend and Break, it breaks as
\[
C_0 + F + T,
\]
where $C_0$ is a section and $T$ is an effective vertical divisor.
Then we have
\[
-K_{Y'/B}. C_0 \geq -K_{Y'/B}. C' \geq g(B) + 2, \quad L.C' > L.C_0.
\]
Inductively we obtain a sequence of sections of decreasing height. This contradicts the Northcott property. Thus our assertion follows.
\end{proof}

Here is the main theorem of this section:

\begin{theo}
\label{theo:LT225.3}
Let $\pi : \mathcal X \to B$ be a del Pezzo fibration such that $-K_{\mathcal X/B}$ is relatively nef.
Let $M$ be a component of $\Sec(\mathcal X/B)$ parametrizing sections $\sigma : B \to \mathcal X$ such that 
\begin{align*}
-K_{\mathcal X/B}.C &\geq \mathsf C(\mathcal X)\\
&:= \max\{3g(B) + 1, -2\mathrm{neg}(\mathcal X, -K_{\mathcal X/B}) + 6g(B)-2, \\
&\qquad\qquad 2g(B)-1 + 2\max\{4g(B), 3g(B)-1 - \mathrm{neg}(\mathcal X, -K_{\mathcal X/B})\}\},
\end{align*}
where $C$ is the image of $\sigma$.
Assume that the closure of the locus swept out by sections parametrized by $M$ is a surface $Y\subset \mathcal X$. Then $a(Y_\eta, -K_{\mathcal X/B}|_{Y_\eta}) \geq a(\mathcal X_\eta, -K_{\mathcal X/B}|_{\mathcal X_\eta})$.

When the equality of $a$-invariants is achieved, these sections satisfy the height bound of Corollary~\ref{coro:LT225.2}. Moreover $Y$ is swept out by a (possibly different) family of sections of height at most
\[
2g(B) - 1 + 2\max\{4g(B), 3g(B)-1 - \mathrm{neg}(\mathcal X, -K_{\mathcal X/B})\}
\]
\end{theo}
\begin{proof}
We follow the proof of \cite[Theorem 5.3]{LT21}.
Let $\phi: \widetilde{Y} \to Y$ be a smooth resolution.
Let $\widetilde{C}$ be the strict transform of a general deformation of $C$.
Under our assumption $\widetilde{C}$ sweeps out $\widetilde{Y}$ and this implies that the generic fiber $\widetilde{Y}_\eta$ is geometrically integral.

By the assumption, we have $-K_{\mathcal X/B}.C \geq 3g(B) + 1$, so the dimension of $M$ is greater than or equal to
\[
-K_{\mathcal X/B}.C + 2(1-g(B)) \geq g(B) + 3.
\]
This implies that $h^0(\widetilde{C}, N_{\widetilde{C}/\widetilde{Y}}) \geq g(B) + 3$, so by the Clifford theorem, we have $\rH^1(\widetilde{C}, N_{\widetilde{C}/\widetilde{Y}}) = 0$.
We conclude
\[
\dim \, M = -K_{\widetilde{Y}/B}.\widetilde{C} + 1-g(B).
\]
Since this has at least the expected dimension, we conclude
\[
(K_{\widetilde{Y}/B} - \phi^*K_{\mathcal X/B}).\widetilde{C} \leq g(B)-1.
\]
It follows from Lemma~\ref{lemm:genus0} that $\widetilde{Y}_\eta$ is isomorphic to $\mathbb P^1_{K(B)}$.

We apply Corollary~\ref{coro:birationalcontraction} and obtain a birational morphism $\rho : \widetilde{Y} \to \mathbb F$ which is an isomorphism in a neighborhood of $\widetilde{C}$.
Then we apply Proposition~\ref{prop:LT224.9}, and write
\[
\widetilde{C} \equiv \widetilde{C}_0 + \ell F + T,
\]
where
\[
\ell = \frac{1}{2}(-K_{\widetilde{Y}/B}.\widetilde{C} - \mathrm{neg}(\mathbb F, -K_{\mathbb F/B})).
\]
We have
\begin{align*}
g(B)-1 &\geq (K_{\widetilde{Y}/B} - \phi^*K_{\mathcal X/B}).\widetilde{C}\\
&\geq K_{\widetilde{Y}/B}.\widetilde{C}- \phi^*K_{\mathcal X/B}.\widetilde{C}_0 +\ell(- \phi^*K_{\mathcal X/B}.F)\\
&\geq K_{\widetilde{Y}/B}.\widetilde{C}+ \mathrm{neg}(\mathcal X, -K_{\mathcal X/B}) +\ell(- \phi^*K_{\mathcal X/B}.F).
\end{align*}
Suppose that $a(Y_\eta, -K_{\mathcal X/B}|_{Y_\eta}) < a(\mathcal X_\eta, -K_{\mathcal X/B})$.
This implies that $- \phi^*K_{\mathcal X/B}.F \geq 3$, so the above inequality becomes
\[
-K_{\widetilde{Y}/B}.\widetilde{C} \leq 3\mathrm{neg}(\mathbb F, -K_{\mathbb F/B}) - 2\mathrm{neg}(\mathcal X, -K_{\mathcal X/B}) + 2g(B)-2.
\]
Using $\mathrm{neg}(\mathbb F, -K_{\mathbb F/B}) \leq g(B)$, we obtain
\[
-K_{\mathcal X/B}.C \leq -K_{\widetilde{Y}/B}.\widetilde{C} + g(B)-1\leq - 2\mathrm{neg}(\mathcal X, -K_{\mathcal X/B}) + 6g(B)-3,
\]
which contradicts our assumption.

Now suppose that the equality of $a$-invariants is achieved so that we have $- \phi^*K_{\mathcal X/B}.F = 2$.
In this case, we have
\[
-\mathrm{neg}(\mathcal X, -K_{\mathcal X/B}) + g(B)-1 \geq - \mathrm{neg}(\mathbb F, -K_{\mathbb F/B}).
\]
So we conclude
\begin{align*}
-K_{\widetilde{Y}/B}.\widetilde{C} & \geq - \phi^*K_{\mathcal X/B}.\widetilde{C} + 1-g(B)\\
& \geq g(B) + 2\max\{4g(B), 3g(B)-1 - \mathrm{neg}(\mathcal X, -K_{\mathcal X/B})\}\\
& \geq  \mathrm{neg}(\mathbb F, -K_{\mathbb F/B}) + 2\max\{4g(B), 2g(B) - \mathrm{neg}(\mathbb F, -K_{\mathbb F/B}) \}.
\end{align*}
For the last claim, we apply Proposition~\ref{prop:LT224.9} with $r = 0$. See the proof of \cite[Theorem 5.3]{LT21} for more details.

\end{proof}

\begin{coro}
\label{coro:nondominant}
Let $\pi : \mathcal X \to B$ be a del Pezzo fibration such that $-K_{\mathcal X/B}$ is relatively nef.
Then there exists a proper closed subset $V \subset \mathcal X$ such that any component $M \subset \Sec(\mathcal X/B)$ parametrizing a non-dominant family of sections will parametrize sections contained in $V$.
\end{coro}

\begin{proof}
Using Theorem~\ref{theo:LT225.3}, one may argue as in \cite[Corollary 5.4]{LT21}.
\end{proof}

We consider surfaces $Y \subset V$ which are flat over $B$ and whose generic fibers are geometrically integral.

\begin{prop}
\label{prop:nondominant_dimension}
Let $\pi : \mathcal X \to B$ be a del Pezzo fibration such that $-K_{\mathcal X/B}$ is relatively nef.
Assume that we have $a(K, Y_\eta, -K_{\mathcal X/B}|_{Y_\eta}) = a(K, \mathcal X_\eta, -K_{\mathcal X/B}|_{\mathcal X_\eta})$. There exists a constant $\mathsf I_{Y}$ such that the following is true:

Let $M$ be a component of $\Sec(\mathcal X/B)$ parametrizing sections $\sigma : B \to \mathcal X$ such that 
$
-K_{\mathcal X/B}.C \geq \mathsf C(\mathcal X)
$
where $C$ is the image of $\sigma$.
Assume that the closure of the locus swept out by sections parametrized by $M$ is a surface $Y\subset \mathcal X$. 
Then we have 
\[
\dim M \leq -K_{\mathcal X/B}.C  + \mathsf I_{Y}.
\]
We set $\mathsf I_{\mathcal X} = \max_{Y \subset V}\{ \mathsf I_{Y}\}$.
\end{prop}

\begin{proof}
We freely use the notation established in the proof of Theorem~\ref{theo:LT225.3}.

First of all, we have
\[
\dim M = -K_{\widetilde{Y}/B}.\widetilde{C} + 1-g(B).
\]
Moreover, since we have 
\[
-K_{\widetilde{Y}/B}|_{\widetilde{Y}_\eta} \sim -K_{\mathcal X/B}|_{\widetilde{Y}_\eta},
\]
the difference
\[
-\phi^*K_{\mathcal X/B}.\widetilde{C} + K_{\widetilde{Y}/B}.\widetilde{C} = O(1),
\]
where the implied constant only depends on $Y$.
Thus our assertion follows.
\end{proof}

\begin{prop}
Let $\pi : \mathcal X \to B$ be a factorial del Pezzo fibration such that $-K_{\mathcal X/B}$ is relatively nef and $(-K_{\mathcal X_\eta})^2 > 1$.
Suppose that we have $a(K, Y_\eta, -K_{\mathcal X/B}|_{Y_\eta}) > a(K, \mathcal X_\eta, -K_{\mathcal X/B}|_{\mathcal X_\eta})$. There exists a constant $\mathsf J_Y$ such that if $C \subset Y$ is a section with $-K_{\mathcal X/B}. C \geq \mathsf J_Y$, then $C$ is non-nef.

We set $\mathsf J_{\mathcal X} = \max_{Y \subset V}\{ \mathsf J_{Y}\}$.
\end{prop}

\begin{proof}
Again we freely use the notation established in the proof of Theorem~\ref{theo:LT225.3}.
First of all, we have
\[
-K_{\widetilde{Y}/B}|_{\widetilde{Y}_\eta} \sim -2K_{\mathcal X/B}|_{\widetilde{Y}_\eta}.
\]
Note that any section of $Y$ is numerically equivalent to a sum of one of the minimal sections and vertical multiple general fibers. For a general fiber $F \subset Y$, we have $Y.F = -1$. Thus our claim follows.
\end{proof}

\section{Dominant families which are not relatively free}
\label{sec:dominant_non-free}

The goal of this section is to generalize \cite[Section 6]{LT21}. It turns out that this is not straightforward, and we have to modify the key statement \cite[Lemma 6.2]{LT21}. Aside from the main ideas of \cite[Section 6]{LT21}, the main new idea in this section is due to ChatGPT.

\subsection{A key proposition}

The first goal of this section is to prove the following proposition which is a generalization of \cite[Lemma 6.2]{LT21} to positive characteristic:

\begin{prop}
\label{prop:keyproposition}
Let $k$ be an algebraically closed field of characteristic $p > 0$. Let $B$ be a smooth projective curve of genus $g(B)$ defined over k. Let $\pi : \mathcal X \to B$ be a del Pezzo fibration. Let $d = (-K_{\mathcal X_\eta})^2$. Then there exist a constant $\mathsf A_d$ only depending on $d$ and constants $\mathsf E_{\mathcal X/B}, \mathsf B_{\mathcal X/B}$ only depending on $\mathcal X/B$ such that the following is true: 

Let $M$ be a component of $\Sec(\mathcal X/B)$ parametrizing a dominant family of sections such that a general member $\sigma : B \to \mathcal X$ satisfies
\[
\mathrm{deg}(-\sigma^*K_{\mathcal X/B}) \geq 6g(B).
\]
Let $\ell < 2g(B)$ be an integer.
Let $N \subset M$ be the closure of an irreducible locus parametrizing sections $\sigma : B \to \mathcal X$ such that $\ell = \mu^{\min}(N_{\sigma})$.
If the general section $\sigma$ parametrized by $N$ is not relatively free and $C = \sigma(B)$ is contained in the smooth locus of $\mathcal X$, then
\begin{enumerate}
\item the normal bundle $N_\sigma$ is unstable and split; and
\item Let $r(N)$ be the maximum number of general points of $\mathcal X$ contained in a general curve $C$ parametrized by $N$.
Then we have
\[
r(N)\leq 3g(B) +1+ \mathsf E_{\mathcal X/B} + \frac{\mathsf A_d\mathrm{deg}(-\sigma^*K_{\mathcal X/B}) + \mathsf B_{\mathcal X/B}}{\log p}.
\]
\end{enumerate}
\end{prop}

First let us prove that $N_\sigma$ must be unstable and split.
Suppose that $N_\sigma$ is semistable.
Let $\mathcal L_1\subset N_\sigma$ be a maximal slope rank $1$ subbundle and we define $\mathcal L_2 = N_\sigma/\mathcal L_1$.
It follows from \cite[Theorem 1]{Nagata} that we have
\[
0 \leq \mathrm{deg}(\mathcal L_2) - \mathrm{deg}(\mathcal L_1) \leq g(B).
\]
On the other hand, we have
\[
\mathrm{deg}(\mathcal L_2) + \mathrm{deg}(\mathcal L_1) \geq 6g(B).
\]
These imply that we have $\mathrm{deg}(\mathcal L_2) \geq \mathrm{deg}(\mathcal L_1) \geq 2g(B)$. We conclude that $h^1(B, N_\sigma) = 0$ and $N_\sigma$ is globally generated. This contradicts the fact that $\sigma$ is not relatively free. Thus $N_\sigma$ is unstable.

Let 
\[
0 \to \mathcal L_2 \to N_\sigma \to \mathcal L_1 \to 0
\]
be the maximal destabilizing exact sequence.
If this is non-split, then it follows from \cite[V. Theorem 2.12.(b)]{Hartshorne} that we have
\[
0 \leq \mathrm{deg}(\mathcal L_2) - \mathrm{deg}(\mathcal L_1) \leq 2g(B)-2.
\]
We conclude that $\mathrm{deg}(\mathcal L_2) \geq \mathrm{deg}(\mathcal L_1) \geq 2g(B)+1$, a contradiction.

From now on we assume that $\sigma$ is general in $N$ and we have a splitting
\[
N_\sigma = \mathcal L_1 \oplus \mathcal L_2, \quad \mathrm{deg}(\mathcal L_2) > \mathrm{deg}(\mathcal L_1), \quad \ell = \mathrm{deg}(\mathcal L_1) < 2g(B).
\]

\subsubsection{Uniform degrees}

After applying a resolution, we may assume that $\mathcal X$ is smooth over $k$.
We consider the relative tangent sheaf
\[
T_{\mathcal X/B} = \mathrm{ker}(T_{\mathcal X} \to \pi^*T_B).
\]
Note that under our assumption $\sigma^*T_{\mathcal X/B} \cong N_\sigma$ is a locally free sheaf.
We consider the projective scheme
\[
 \rho : \mathcal P_{\mathcal X} = \mathrm{Proj}(\mathrm{Sym}(T_{\mathcal X/B})) \to \mathcal X, \xi_{\mathcal X} = \mathcal O_{\mathcal P_{\mathcal X}}(1).
\]
In this situation, our section $\sigma$ lifts to a section $\widetilde{\sigma} : B \to \mathcal P_{\mathcal X}$ such that
\[
\mathrm{deg}(\widetilde{\sigma}^*\xi_{\mathcal X} ) = \ell.
\]
Here we consider a component $N_{\mathcal P_{\mathcal X}}$ of $\mathrm{Sec}(\mathcal P_{\mathcal X}/B, \ell)$ which maps to $N$ dominantly.
We will construct another birational model of $\mathcal P_{\mathcal X}$.
Then we consider the corresponding component of sections of that birational model, and estimate the degree of a slice of that component.

Let $X = \mathcal X_\eta$ be a smooth del Pezzo surface defined over $K(B)$.
It is well-known that $\mathcal O_X(-3K_X)$ is very ample, and by the Riemann--Roch theorem, we have $h^0(X, \mathcal O(-3K_X)) = 6d + 1$. So we may fix an embedding
\[
X \hookrightarrow \mathbb P_{K(B)}^{6d}, \mathcal O_{\mathbb P_{K(B)}^{6d}}(1)|_X \cong \mathcal O(-3K_X).
\]
On the other hand, we have
\[
T_X \cong \Omega^1_X\otimes \mathcal O(-K_X).
\]
Hence we obtain
\[
\Omega_{\mathbb P_{K(B)}^{6d}}^1(2)|_X \twoheadrightarrow \Omega_X^1\otimes \mathcal O(-6K_S) \cong T_X \otimes \mathcal O(-5K_X).
\]
Since $\Omega_{\mathbb P_{K(B)}^{6d}}^1(2)$ is generated by $x_idx_j - x_jdx_i$, we obtain
\[
\mathcal O_X^{n} \twoheadrightarrow T_X \otimes \mathcal O(-5K_X), n = \binom{6d+1}{2}.
\]
We have
\[
\rho_X : P_X = \mathbb P(T_X) \to X, \xi_X = \mathcal O_X(1).
\]
The above surjection implies that we have an embedding
\[
P_X \hookrightarrow X \times \mathbb P^{n-1} \hookrightarrow \mathbb P^{6d} \times \mathbb P^{n-1},
\]
with the restrictions
\[
\mathcal O(1, 0)|_{P_X} \cong \rho^*_X\mathcal O(-3K_X), \quad \mathcal O(0,1)|_{P_X} \cong \xi_X \otimes \rho^*_X\mathcal O(-5K_X).
\]
After applying the Segre embedding
\[
P_X \hookrightarrow \mathbb P^{6d} \times \mathbb P^{n-1} \hookrightarrow \mathbb P^{N_d}, \quad N_d + 1 = (6d + 1)\binom{6d+1}{2},
\]
we have
\[
\mathcal O(1)|_{P_X} \cong \xi_X \otimes \rho_X^*\mathcal O(-8K_X).
\]
\begin{lemm}
There exists a constant $\mathsf D_d > 0$ only depending on $d = (-K_X)^2$ such that $P_X \subset \mathbb P^{N_d}$ is defined by equations of degree at most $\mathsf D_d$.
\end{lemm}

\begin{proof}
Let $\mathcal S \to U$ be the flat family of $X \subset \mathbb P^{6d}_{\mathbb Z}$ over $\Spec \mathbb Z$.
Then the above discussion shows that we still have a surjection
\[
\mathcal O_{\mathcal S}^n \twoheadrightarrow \Omega^1_{\mathcal S/U}(2).
\]
Thus the corresponding flat family of $P_X \subset \mathbb P^{N_d}$ is realized as the part of the relative Hilbert scheme $\mathrm{Hilb}(\mathbb P^{N_d}_U/U)$. Since $U$ is of finite type over $\Spec \mathbb Z$, by the noetherian induction it follows from \cite[Lemma 0B5T]{stacks} that there exists $\mathsf D_d > 0$ only depending on $d$ such that $P_X \subset \mathbb P^{N_d}$ is defined by equations of degree at most $\mathsf D_d$ across all characteristics. Thus our assertion follows.
\end{proof}

Let 
\[
\mathcal Z \subset B \times \mathbb P^{6d} \times \mathbb P^{n-1}
\]
be the closure of $P_X \subset \mathbb P^{6d}_{K(B)} \times \mathbb P^{n-1}_{K(B)}$.
Then there is a natural identification of the generic fiber of $\mathcal P_{\mathcal X}$ and $\mathcal Z$. Let $\Gamma$ be the normalization of the graph of this birational map between $\mathcal P_{\mathcal X}$ and $\mathcal Z$. Note that it admits two projections
\[
\rho_{\mathcal P_{\mathcal X}} : \Gamma \to \mathcal P_{\mathcal X}, \quad \rho_{\mathcal Z} : \Gamma \to \mathcal Z.
\]
Let $N_{\Gamma}$ be the component of $\mathrm{Sec}(\Gamma/B)$ parametrizing the strict transforms of general members of $N_{\mathcal P_{\mathcal X}}$ which maps dominantly to $N_{\mathcal P_{\mathcal X}}$ via $\Gamma \to \mathcal P_{\mathcal X}$.

Then there exist vertical divisors $D_1, D_2$ of $\Gamma$ over $B$ such that
\[
\rho_{\mathcal Z}^*\mathcal O(1, 0) \sim -3\rho_{\mathcal P_{\mathcal X}}^*\rho^*K_{\mathcal X/B} + D_1, \quad \rho_{\mathcal Z}^*\mathcal O(0, 1) \sim \rho_{\mathcal P_{\mathcal X}}^*\xi_{\mathcal X} -5\rho_{\mathcal P_{\mathcal X}}^*\rho^*K_{\mathcal X/B} + D_2.
\]
Let $h = -\mathrm{deg}(\sigma^*K_{\mathcal X/B})$. Then we conclude that there exist constants $e_1, e_2 > 0$ only depending on $\mathcal X/B$ such that
 the corresponding lifts of sections have bidegree $(a, b)$ such that 
 \[
 a = 3h + \delta_1, \quad b = \ell + 5h + \delta_2,
\]
where $|\delta_1|\leq e_1$ and $|\delta_2|\leq e_2$.

Our component $N_{\Gamma}$ maps to some component $M_{\mathcal Z}$ of $\mathrm{Sec}(\mathcal Z/B)$. Note that this map does not need to be dominant and a general member of $M_{\mathcal Z}$ corresponds to sections of height $h'$ and degree $\ell'$ on $\mathcal P_{\mathcal X}$. Then we can conclude that
\[
|h-h'|\leq \frac{2e_1}{3}, \quad \ell' \leq \ell + \frac{10e_1}{3} + 2e_2.
\]
We define
\[
\mathsf E_{\mathcal X/B} = \left\lceil \frac{10e_1}{3} + 2e_2 \right\rceil.
\]
Thus the corresponding section $\sigma' : B \to \mathcal X$ satisfies that $N_{\sigma'}$ admits a quotient to $\mathcal L_1'$ such that
\[
\mathrm{deg}(\mathcal L_1') \leq 2g(B) + \mathsf E_{\mathcal X/B}.
\]
We have the following morphism
\[
M_{\mathcal Z} \to \Pic^{a+b}(B), [\widetilde{\sigma}' : B \to \mathcal Z] \to \widetilde{\sigma}'^*\mathcal O_{\mathbb P^{N_d}}(1).
\]
Let $\mathcal A$ be a general member of this image.
The fiber $M_{\mathcal Z, \mathcal A}$ is a subscheme of 
\[
\mathbb P(\rH^0(B, \mathcal A)^{N_d + 1}),
\]
and the degrees of equations for the closure are at most $\mathsf D_d$.
On the other hand, the dimension of the above projective space is given by
\[
\nu = (N_d + 1)h^0(B, \mathcal A)-1, 
\]
which is at most 
\[
8(N_d + 1)h + (N_d+1)(2g(B) + e_1 + e_2) - 1.
\]
In particular, by B\'ezout's inequality, we have
\[
\deg(\overline{M_{\mathcal Z, \mathcal A}}) \leq \mathsf D_d^{\nu}.
\]
We set
\[
\mathsf A_d = 8(N_d + 1)\log D_d, \quad \mathsf B_{\mathcal X/B} = (N_d+1)(2g(B) + e_1 + e_2) - 1)\log D_d,
\]
and we conclude the following lemma:
\begin{lemm}
\label{lemm:degree_component}
We have
\[
\mathrm{deg}(\overline{M_{\mathcal Z, \mathcal A}}) \leq e^{\mathsf A_d h + \mathsf B_{\mathcal X/B}}.
\]
\end{lemm}

\subsubsection{Inseparable degrees}

There is a non-empty Zariski open subset $M_{\mathcal Z}^\circ$ such that $M_{\mathcal Z}^\circ$ maps to  $\Sec(\mathcal X/B)$. Let $b_1, \cdots, b_{r(N)}$ be general points on $B$. Then we have a dominant morphism
\[
\psi : M_{\mathcal Z}^\circ \to \mathcal X_{b_1} \times \cdots \times \mathcal X_{b_{r(N)}}.
\]
The image of $M_{\mathcal Z, \mathcal A}^\circ$ has dimension at least $2r(N)-g(B)$.
On the other hand, we have
\[
\phi : \rH^0(B, N_{\sigma'}) \to \oplus_{i = 1}^{r(N)}N_{\sigma'}|_{b_i}
\]
The image of the contribution of the kernel of $N_{\sigma'} \to \mathcal L_1'$ has dimension at most $r(N)$,
and we also have
\[
h^0(B, \mathcal L_1') \leq 2g(B)+1 + \mathsf E_{\mathcal X/B}.
\]
Hence the rank of $\phi$ is at most
\[
r(N) + 2g(B) + 1 +  \mathsf E_{\mathcal X/B}.
\]
Thus the dimension of the cokernel of $\phi$ is at least
\[
2r(N) - g(B) - (r(N) + 2g(B) + 1 +  \mathsf E_{\mathcal X/B}) = r(N) - 3g(B) - 1 -\mathsf E_{\mathcal X/B}.
\]
Let $P \subset \mathbb P(\rH^0(B, \mathcal A)^{N_d + 1})$ be a general linear subspace such that
\[
\psi': M_{\mathcal Z, \mathcal A}^\circ \cap P \to \psi(M_{\mathcal Z, \mathcal A}^\circ)
\]
is dominant and generically finite. Then the above estimate shows that the inseparable degree of $\psi'$ is at least
\[
p^{r(N) - 3g(B) - 1 -\mathsf E_{\mathcal X/B}}.
\]
Finally we need the following lemma:
\begin{lemm}
\label{lemm:degreelemma}
Let $Y \subset \mathbb P^n$ and $Y' \subset \prod_{i = 1}^r \mathbb P^{n_i}$ be projective varieties and let $H$ be a hyperplane class on $Y$ and $L_i$ be the pullback of a hyperplane class on $Y'$ from $\mathbb P^{n_i}$. Suppose that we have a dominant, generically finite rational map $\phi : Y \to Y'$. Let $p : W \to Y$, $q : W \to Y'$ be the closure of the graph of $\phi$. Assume that we have
\[
p^*H \sim q^*L_i + E_i
\]
for some effective divisor $E_i$ for any $i$. Then we have
\[
\mathrm{deg} \, \phi \leq H^{\dim Y}.
\]
\end{lemm}
\begin{proof}
Let $\dim Y = s$. Then there exist non-negative integers $a_1, \cdots, a_r$ such that 
\[
a_1 + \cdots + a_r = s, \quad q^*L_1^{a_1} \cdots q^*L_r^{a_r} > 0.
\]
Let $A_1, \cdots, A_s$ be the $s$ factors of $L_1^{a_1} \cdots L_r^{a_r}$. Then we have
\[
p^*H^s - q^*A_1\cdots q^*A_s = \sum_{j = 1}^{s} q^*A_1 \cdots q^*A_{j-1} (p^*H - q^*A_j)p^*H^{s-j} \geq 0.
\]
Thus our assertion follows.
\end{proof}
Since the pullback of $-3K_{\mathcal X_b}$ via $\psi$ is contained in a hyperplane section from $\mathbb P(\rH^0(B, \mathcal A)^{N_d + 1})$, it follows from Lemmas~\ref{lemm:degree_component} and \ref{lemm:degreelemma} that we have
\[
p^{r(N) - 3g(B) - 1 -\mathsf E_{\mathcal X/B}} \leq e^{\mathsf A_d h + \mathsf B_{\mathcal X/B}}
\]
Thus Proposition~\ref{prop:keyproposition} follows.

\subsection{Dominant, but not relatively free components}

First we introduce the following definition:

\begin{defi}
Let $\pi : \mathcal X \to B$ be a del Pezzo fibration. Let $\beta: \mathcal Y \to \mathcal X$ be a smooth resolution of singularities such that $\beta_\eta : \mathcal Y_\eta \to \mathcal X_\eta$ is an isomorphism. Note that $K_{\mathcal Y/\mathcal X}$ is a vertical effective divisor. We define
\begin{align*}
m(\mathcal Y/\mathcal X) = \max\{ K_{\mathcal Y/\mathcal X}.\sigma'(B) \, | \, \sigma' \in \Sec(\mathcal Y/B)\}.
\end{align*}
Then let $\beta : \mathcal Y \to \mathcal X$ run over such resolutions, and we define
\[
m(\mathcal X/B) = \min\{ m(\mathcal Y/\mathcal X) \, | \, \beta : \mathcal Y \to \mathcal X \text{ a resolution} \}.
\]
\end{defi}

\begin{coro}
\label{coro:LT22coro6.4}
Let $\pi : \mathcal X \to B$ be a del Pezzo fibration. There exist non-negative constants $\mathsf E_{\mathcal X/B}, \mathsf B_{\mathcal X/B}$ such that the following is true. Let $M$ be a component of $\Sec(\mathcal X/B)$ parametrizing a dominant family of sections $\sigma: B \to \mathcal X$ such that
\[
\deg (-\sigma^*K_{\mathcal X/B}) \geq 6g(B) + m(\mathcal X/B).
\]
Suppose that a general member of $M$ is not relatively free. Let $r(M)$ be the number of general points which a general section of $M$ contains. Then we have
\[
r(M)\leq 3g(B) +1+ \mathsf E_{\mathcal X/B} + \frac{\mathsf A_d\mathrm{deg}(-\sigma^*K_{\mathcal X/B}) + \mathsf B_{\mathcal X/B}}{\log p}.
\]
\end{coro}

\begin{proof}
One may argue as in \cite[Corollary 6.4]{LT21} using Proposition~\ref{prop:keyproposition}.
\end{proof}

The following theorem is a generalization of a half of \cite[Theorem 6.6]{LT21}:

\begin{theo}
\label{theo:dominantbutnotfree}
Assume that $p$ is sufficiently large so that we have $\mathsf A_d/\log p < 1/8$.
Let $\pi : \mathcal X \to B$ be a del Pezzo fibration such that $-K_{\mathcal X/B}$ is relatively nef.
Let $M$ be a component of $\Sec(\mathcal X/B)$ parametrizing a dominant family of sections $\sigma : B \to \mathcal X$ with $C = \sigma(B)$ such that for a general $[\sigma] \in M$, $\sigma$ is not relatively free and we have
\begin{align*}
&-K_{\mathcal X/B}.C \geq \max\Big\{ 6g(B) + m(\mathcal X/B), \frac{4}{3}(9g(B) + 2\mathsf E_{\mathcal X/B}  + 2\mathsf B_{\mathcal X/B} + 3),\\
& -8 \mathrm{neg}(\mathcal X/B, -K_{\mathcal X/B})  +  13 + 96g(B)+ 24\mathsf E_{\mathcal X/B}  + 24\mathsf B_{\mathcal X/B}\Big\}.
\end{align*}
Let $r(M)$ denote the maximal number of general points contained in a deformation of $C$ in $M$.
Fix $r(M)$ general points of $\mathcal X$ and fix a component $N$ of the sublocus of $M$ parametrizing sections through these general points.
Then the sections parametrized by $N$ will sweep out a surface $Y$ that satisfies $a(Y_\eta, -K_{\mathcal X/B}|_{Y_\eta}) = a(\mathcal X_\eta, -K_{\mathcal X/B}|_{\mathcal X_\eta})$. 
\end{theo}

\begin{proof}
First, by Corollary~\ref{coro:LT22coro6.4}, we have
\[
r(M) \leq \frac{\mathsf A_d }{\log p} \mathrm{deg}(-\sigma^*K_{\mathcal X/B}) + 3g(B) +1+ \mathsf E_{\mathcal X/B} +\mathsf B_{\mathcal X/B}.
\]
Thus, under our assumption, we have
\[
-K_{\mathcal X/B}.C + 2 - 2g(B) -2r(M) > -\frac{3}{4}K_{\mathcal X/B}.C   -8g(B) - 2\mathsf E_{\mathcal X/B}  - 2\mathsf B_{\mathcal X/B} \geq 3 + g(B).
\]
Thus sections parametrized by $N$ sweep out a surface $Y$.
Let $\phi : \widetilde{Y} \to Y$ be a resolution and $\widetilde{C} \subset \widetilde{Y}$ be the strict transform of a general deformation of $C$ in $Y$. Since we have at least $(g(B) + 3)$-dimensional family of deformations of $\widetilde{C}$ in $\widetilde{Y}$, we conclude that
\[
h^0(\widetilde{C}, N_{\widetilde{C}/\widetilde{Y}}) > g(B),
\]
so by Clifford theorem, the degree of $N_{\widetilde{C}/\widetilde{Y}}$ is greater than or equal to $2g(B)$. In particular, we have $h^1(\widetilde{C}, N_{\widetilde{C}/\widetilde{Y}}) = 0$.

We conclude that the family of deformations of $\widetilde{C}$ in $\widetilde{Y}$ has the expected dimension, so we conclude that
\begin{align}
\label{equation:boundwithr}
&-K_{\widetilde{Y}/B}.\widetilde{C} + 1 - g(B) \geq -K_{\mathcal X/B}.C + 2 - 2g(B) -2r(M) \\
&\geq -\frac{3}{4}K_{\mathcal X/B}.C   -8g(B) - 2\mathsf E_{\mathcal X/B}  - 2\mathsf B_{\mathcal X/B} \geq g(B) + 2.
\end{align}
Thus by Proposition~\ref{lemm:genus0}, the generic fiber $\widetilde{Y}_\eta$ is isomorphic to $\mathbb P^1_\eta$.
Apply Corollary~\ref{coro:birationalcontraction} and we obtain a ruled surface $\mathbb F \to B$ and a birational morphism $\rho : \widetilde{Y} \to \mathbb F$ which is an isomorphism in a neighborhood of $\widetilde{C}$.
As in Proposition~\ref{prop:LT224.9}, we can write $\widetilde{C} \equiv \widetilde{C}_0 + \ell F + T$ where
\[
\ell = \frac{1}{2}(-K_{\widetilde{Y}/B}.\widetilde{C} - \mathrm{neg}(\mathbb F, -K_{\mathbb F/B})).
\]
Then we have 
\begin{align*}
-K_{\widetilde{Y}/B}.\widetilde{C} &\geq -K_{\mathcal X/B}.C + 1 - g(B) -2r(M) \\
& \geq -\frac{3}{4}K_{\mathcal X/B}.C -1- 7g(B)- 2\mathsf E_{\mathcal X/B}  - 2\mathsf B_{\mathcal X/B}\\
& \geq -\frac{3}{4}\phi^*K_{\mathcal X/B}.\widetilde{C}_0  - \frac{3\ell}{4}\phi^*K_{\mathcal X/B}.F  -\frac{3}{4}\phi^*K_{\mathcal X/B}.T -1- 7g(B)- 2\mathsf E_{\mathcal X/B}  - 2\mathsf B_{\mathcal X/B}\\
& \geq \frac{3}{4} \mathrm{neg}(\mathcal X/B, -K_{\mathcal X/B}) - \frac{3\ell}{4}\phi^*K_{\mathcal X/B}.F -  1- 7g(B)- 2\mathsf E_{\mathcal X/B}  - 2\mathsf B_{\mathcal X/B}.
\end{align*}
Suppose that there is an inequality that
\[
a(Y_\eta, -K_{\mathcal X/B}|_{Y_\eta}) < a(\mathcal X_\eta, -K_{\mathcal X_\eta}). 
\]
This is equivalent to saying that $-\phi^*K_{\mathcal X/B}.F \geq 3$.
This implies that
\[
-K_{\widetilde{Y}/B}.\widetilde{C} \geq \frac{9}{8}(-K_{\widetilde{Y}/B}.\widetilde{C} ) - \frac{9}{8}\mathrm{neg}(\mathbb F/B, -K_{\mathbb F/B}) +\frac{3}{4} \mathrm{neg}(\mathcal X/B, -K_{\mathcal X/B})  -  1- 7g(B)- 2\mathsf E_{\mathcal X/B}  - 2\mathsf B_{\mathcal X/B},
\]
which reduces to
\[
\frac{1}{8}(-K_{\widetilde{Y}/B}.\widetilde{C}) \leq \frac{9}{8}\mathrm{neg}(\mathbb F/B, -K_{\mathbb F/B}) -\frac{3}{4} \mathrm{neg}(\mathcal X/B, -K_{\mathcal X/B})  +  1+ 7g(B)+ 2\mathsf E_{\mathcal X/B}  + 2\mathsf B_{\mathcal X/B}.
\]
By Corollary~\ref{coro:birationalcontraction}, we conclude that
\[
-K_{\widetilde{Y}/B}.\widetilde{C} \leq  -6 \mathrm{neg}(\mathcal X/B, -K_{\mathcal X/B})  +  8 + 65g(B)+ 16\mathsf E_{\mathcal X/B}  + 16\mathsf B_{\mathcal X/B}.
\]
It follows that
\[
-K_{\mathcal X/B}.C \leq -8 \mathrm{neg}(\mathcal X/B, -K_{\mathcal X/B})  +  12 + 96g(B)+ 24\mathsf E_{\mathcal X/B}  + 24\mathsf B_{\mathcal X/B}.
\]
This contradicts our assumption.
Thus we conclude that 
\[
a(Y_\eta, -K_{\mathcal X/B}|_{Y_\eta}) \geq a(\mathcal X_\eta, -K_{\mathcal X_\eta}). 
\]
However, it follows from \cite[Theorem 1.1, Theorem 1.9, and Theorem 1.12]{BLRT21} that $F$ cannot be the anticanonical line. Thus we conclude
\[
a(Y_\eta, -K_{\mathcal X/B}|_{Y_\eta}) = a(\mathcal X_\eta, -K_{\mathcal X_\eta}),
\]
i.e., $-\phi^*K_{\mathcal X/B}.F = 2$.

\end{proof}

\begin{coro}
\label{coro:keyproposition2}
Let $k$ be an algebraically closed field of characteristic $p \geq 11$. Let $B$ be a smooth projective curve of genus $g(B)$ defined over k. Let $\pi : \mathcal X \to B$ be a del Pezzo fibration such that $-K_{\mathcal X/B}$ is relatively nef. Let $d = (-K_{\mathcal X_\eta})^2$. Assume that we have $\epsilon := \mathsf A_d/\log p < 1/8$.
Then there exists a constant $\mathsf C_{\epsilon, \mathcal X}$ only depending on $\epsilon$ and $\mathcal X/B$ such that the following is true: 

Let $M$ be a component of $\Sec(\mathcal X/B)$ parametrizing a dominant family of sections $\sigma : B \to \mathcal X$.
Suppose that the general section parametrized by $M$ is not relatively free.
 Let $r(M)$ be the maximum number of general points of $\mathcal X$ contained in a general curve $C$ parametrized by $M$.
Then we have
\[
r(M)\leq \mathsf C_{\epsilon, \mathcal X}.
\]
\end{coro}

\begin{proof}
We use the notation established in Theorem~\ref{theo:dominantbutnotfree}.
Since we want to prove that $r(M)$ is uniformly bounded, we may assume that the anticanonical height of $\sigma$ is sufficiently large.

We fix $r(M)$ general points, and consider the surface $Y$ swept out by general sections parametrized by $M$ passing through those general points.
It follows from \cite[Theorem 1.2]{BLRT21} that a general $F$ is free on any general fiber $\mathcal X_b$ containing it. In particular, its image on $\mathcal X$ is a rational conic with at worst nodal singularities.

We take a resolution $\beta : \widetilde{X} \to \mathcal X$ achieving $m(\mathcal X/B)$ and take the strict transform $Y' \subset \widetilde{X}$ of $Y$. Choose a resolution $\phi : \widetilde{Y} \to Y'$. Relative nefness implies
\begin{align*}
-\phi^*K_{\widetilde{\mathcal X}/B}.\widetilde{C} &\geq \mathrm{neg}(\mathcal X/B, -K_{\mathcal X/B}) + 2\ell  - m(\mathcal X/B)\\
& = \mathrm{neg}(\mathcal X/B, -K_{\mathcal X/B}) - \mathrm{neg}(\mathbb F, -K_{\mathbb F/B}) - K_{\widetilde{Y}/B}.\widetilde{C} - m(\mathcal X/B).
\end{align*}
Then we have
\[
\mathrm{neg}(\mathcal X/B, -K_{\mathcal X/B}) - c - m(\mathcal X/B) \leq \mathrm{neg}(\mathbb F, -K_{\mathbb F/B}) \leq g(B),
\]
where $c = -\phi^*K_{\widetilde{\mathcal X}/B}.\widetilde{C} + K_{\widetilde{Y}/B}.\widetilde{C}$.
Note that we have
\[
c \leq 2r(M) + g(B) -1.
\]

Recall that we consider $\rho : \widetilde{Y} \to \mathbb F$. Now we consider general sections $C_1$ on $\mathbb F$ such that
\[
-K_{\mathbb F/B}.C_1 = \mathrm{neg}(\mathbb F/B, -K_{\mathbb F/B}) + 2 \max\{4g(B), 2g(B)-\mathrm{neg}(\mathbb F/B, -K_{\mathbb F/B})\} + 2r(M).
\]
It follows from Proposition~\ref{prop:LT224.9} that they are relatively free and pass through $r(M)$ general points. Let $\widetilde{C}_1 \subset \widetilde{Y}$ be the strict transform of $C_1$.
Since the numerical classes of $\widetilde{C}$ and $\widetilde{C}_1$ differ by a multiple of a general fiber,
 we conclude
\begin{align*}
-\phi^*K_{\widetilde{\mathcal X}/B}.\widetilde{C}_1 &=  c  -K_{\widetilde{Y}/B}.\widetilde{C}_1 \\
&= c + \mathrm{neg}(\mathbb F/B, -K_{\mathbb F/B}) + 2 \max\{4g(B), 2g(B)-\mathrm{neg}(\mathbb F/B, -K_{\mathbb F/B})\} + 2r(M)\\
& \leq 4r(M) + 2g(B)-1 + 2 \max\{4g(B), 3g(B)-1 + 2r(M)+m(\mathcal X/B)-\mathrm{neg}(\mathcal X/B, -K_{\mathcal X/B})\}\\
& \leq 8r(M) + \mathsf D_{\mathcal X/B}.
\end{align*}
Here we used (\ref{equation:boundwithr}).
Also note that we have
\[
-K_{\widetilde{Y}/B}.\widetilde{C}_1= \mathrm{neg}(\mathbb F/B, -K_{\mathbb F/B}) + 2 \max\{4g(B), 2g(B)-\mathrm{neg}(\mathbb F/B, -K_{\mathbb F/B})\} + 2r(M)\geq c + 4g(B) -1.
\]

Now $\sigma_1 : B \to \widetilde{\mathcal X}$ induced by $\widetilde{C}_1$ goes through $r(M)$ general points on $\widetilde{\mathcal X}$. Moreover it follows from the proof of \cite[Lemma 6.8]{LT21} that the minimal quotient $\mathcal L_1$ of $N_\sigma$ and the minimal quotient $\mathcal L_1'$ of $N_{\sigma_1}$ are isomorphic. (\cite[Lemma 6.8]{LT21} is stated in characteristic $0$, but its proof is valid in positive characteristic as well.)
Also we should note that 
\[
-\phi^*K_{\widetilde{\mathcal X}/B}.\widetilde{C}_1 = c  -K_{\widetilde{Y}/B}.\widetilde{C}_1 \geq 2r(M) + \mathrm{neg}(\mathcal X/B, -K_{\mathcal X/B})  - \mathrm{neg}(\mathbb F, -K_{\mathbb F/B})-m(\mathcal X/B).
\]
We are trying to prove that $r(M)$ is uniformly bounded.
So we may assume that this is sufficiently large.
It follows from Proposition~\ref{prop:keyproposition} that we have
\begin{align*}
r(M)&\leq 3g(B) +1+ \mathsf E_{\mathcal X/B} + \frac{\mathsf A_d\mathrm{deg}(-\sigma_1^*K_{\mathcal X/B}) + \mathsf B_{\mathcal X/B}}{\log p}\\
& \leq 3g(B) +1+ \mathsf E_{\mathcal X/B} + \frac{\mathsf A_d(8r(M) + \mathsf D_{\mathcal X/B})+ \mathsf B_{\mathcal X/B}}{\log p}.
\end{align*}
Under the assumption that $\epsilon = \mathsf A_d/\log p < 1/8$, 
this implies that
\[
(1-8\epsilon)r(M) = O(1),
\]
where the implied constant only depends on $\mathcal X$. Thus our assertion follows.
\end{proof}

Finally we come to the main theorems of this section:

\begin{theo}
\label{theo:LT226.6}
Let $k$ be an algebraically closed field of characteristic $p \geq 11$.
We assume that $\epsilon= \mathsf A_d/\log p < 1/8$.
Let $\pi : \mathcal X \to B$ be a del Pezzo fibration such that $-K_{\mathcal X/B}$ is relatively nef.
Then there exist two constants $\mathsf F_{\mathcal X, \epsilon}, \mathsf G_{\mathcal X, \epsilon}$ only depending on $\epsilon$ and $\mathcal X$ such that the following is true:

Let $M$ be a component of $\Sec(\mathcal X/B)$ parametrizing a dominant family of sections $\sigma : B \to \mathcal X$ such that $\deg(-\sigma^*K_{\mathcal X/B}) \geq \mathsf F_{\mathcal X, \epsilon}$.
Suppose that the general section parametrized by $M$ is not relatively free.

Let $r(M)$ denote the maximal number of general points contained in a deformation of $C = \sigma(B)$ in $M$.
Fix $r(M)$ general points of $\mathcal X$ and fix a component $N$ of the sublocus of $M$ parametrizing sections through these general points.
The sections parametrized by $N$ will sweep out a surface $Y$ that satisfies $a(Y_\eta, -K_{\mathcal X/B}|_{Y_\eta}) = a(\mathcal X_\eta, -K_{\mathcal X/B}|_{\mathcal X_\eta})$. Furthermore there is a component $M_1$ of $\Sec(\mathcal X/B)$ which satisfies the following conditions:
\begin{enumerate}
\item Sections $\sigma_1$ parametrized by $M_1$ have height $\deg(-\sigma_1^*K_{\mathcal X/B}) \leq \mathsf G_{\mathcal X, \epsilon}$;
\item The general surface $Y$ constructed above is swept out by sections parametrized by a sublocus of $M_1$; and
\item There is an integer $r \geq 1$ such that the closure of $M$ in $\overline{M}_{g(B), 0}(\mathcal X)$ contains a stable map which consists of a section of $M_1$ and $r$ general fibers of $Y \to B$.
\end{enumerate}

\end{theo}

\begin{proof}
With Corollary~\ref{coro:keyproposition2} in hand, the proof of \cite[Theorem 6.6]{LT21} verifies this

\end{proof}

As a corollary, we have
\begin{coro}
Let $k$ be an algebraically closed field of characteristic $p \geq 11$.
We assume that $\epsilon= \mathsf A_d/\log p < 1/8$.
Let $\pi : \mathcal X \to B$ be a del Pezzo fibration such that $-K_{\mathcal X/B}$ is relatively nef.

Then there is a bounded proper family $\mathcal Y  \to  N \subset \mathrm{Hilb}(\mathcal X)$ of $2$-dimensional closed subschemes $Y \subset \mathcal X$ with $-K_{\mathcal X_\eta}.Y_\eta = 2$ such that every component $M \subset \Sec(\mathcal X/B)$ parametrizing a dominant family of non-relatively free sections $\sigma$ with $\deg(-\sigma^*K_{\mathcal X/B}) \geq \mathsf F_{\mathcal X, \epsilon}$ will parametrize sections contained in some $Y$.

\end{coro}

\begin{proof}
One may argue as in \cite[Corollary 6.7]{LT21}.
\end{proof}

\begin{theo}
\label{theo:dominant_dimension}
Let $k$ be an algebraically closed field of characteristic $p \geq 11$.
We assume that $\epsilon= \mathsf A_d/\log p < 1/8$.
Let $\pi : \mathcal X \to B$ be a del Pezzo fibration such that $-K_{\mathcal X/B}$ is relatively nef.
Then there exists a constant $\mathsf H_{\mathcal X, \epsilon}$ only depending on $\epsilon$ and $\mathcal X$ such that the following is true:

Let $M$ be a component of $\Sec(\mathcal X/B)$ parametrizing a dominant family of sections $\sigma$ which are not relatively free.
Then we have
\[
\dim M \leq \deg(-\sigma^*K_{\mathcal X/B}) + \mathsf H_{\mathcal X, \epsilon}.
\]

\end{theo}

\begin{proof}
In the proof of Corollary~\ref{coro:keyproposition2}, we have a uniform bound of
\[
-c = -K_{\widetilde{Y}/B}.\widetilde{C} + \phi^*K_{\widetilde{\mathcal X}/B}.\widetilde{C},
\]
which is given as 
\[
\mathrm{neg}(\mathbb F, -K_{\mathbb F/B}) -  \mathrm{neg}(\mathcal X/B, -K_{\mathcal X/B}) + m(\mathcal X/B)\leq g(B) -\mathrm{neg}(\mathcal X/B, -K_{\mathcal X/B}) + m(\mathcal X/B).
\]
Since we have
\[
\dim M -2r(M) \leq -K_{\widetilde{Y}/B}.\widetilde{C} + 1 - g(B),
\]
our claim follows.
\end{proof}

\section{An approximation of the linear growth conjecture}

In this section, we prove Theorem~\ref{theo:mainI} and Theorem~\ref{theo:mainII}.
Theorem~\ref{theo:mainI} follows from Theorem~\ref{theo:mainII} and Lemma~\ref{lemm:semiample}.
Thus our goal here is to prove Theorem~\ref{theo:mainII}.

Let $k = \mathbb F_q$ be a finite field of characteristic $p \geq 11$. 
We assume that $e^{8\mathsf A_d} < p$ where $\mathsf A_d$ is a constant from Section~\ref{sec:dominant_non-free}.
Let $B$ be a smooth geometrically integral projective curve defined over $k$. Let $K = K(B)$ be the function field of $B$.
Let $X$ be a smooth del Pezzo surface of degree $d \geq 1$ defined over $K$.
First we recall the following lemma:
\begin{lemm}
\label{lemm:twobounded}
Let $\pi_i: \mathcal X_i \to B (i = 1, 2)$ be two integral models of $X$ which are $\mathbb Q$-Gorenstein. Then there exist constants $c_1, c_2$ such that for any rational point $x \in X(K)$ and the corresponding sections $\sigma_i : B \to \mathcal X_i$, we have
\[
\deg(-\sigma_1^*K_{\mathcal X_1/B}) + c_1 \leq \deg(-\sigma_2^*K_{\mathcal X_2/B}) \leq \deg(-\sigma_1^*K_{\mathcal X_1/B}) + c_2.
\]
\end{lemm}

Thus to prove Theorem~\ref{theo:mainII}, it suffices to prove it for one anticanonical height associated to a smooth model $\pi : \mathcal X \to B$.

Under Assumption~\ref{assu:semiample}, we have a Gorenstein terminal model $\pi' : \mathcal X_{\overline{k}}' \to B_{\overline{k}}$ defined over $\overline{k}$.
Let $V \subset X$ be the union of Galois orbits of closures of $-K_{X_{\overline{k}}}$-lines on $X_{\overline{k}}$.
Let $\mathcal V \subset \mathcal X$ and $\mathcal V'_{\overline{k}} \subset \mathcal X_{\overline{k}}'$ be the closures of $V$.

For the asymptotic formula, we only need to consider sections of sufficiently large height.
Then it follows from Proposition~\ref{prop:nondominant_dimension} and Theorem~\ref{theo:dominant_dimension} applying to $\mathcal X_{\overline{k}}'$ that there exists some uniform constant $\mathsf S_{\mathcal X_{\overline{k}}}$ such that for any component $M$ of $\Sec(\mathcal X_{\overline{k}}/B)$ of sufficiently large height not contained in $\Sec(\mathcal V/B)$, we have
\[
\dim M \leq \deg(-\sigma^*K_{\mathcal X/B}) + \mathsf S_{\mathcal X_{\overline{k}}}.
\]
Indeed, a Zariski open set of such a component corresponds to a locus of a component $M'$ of $\Sec(\mathcal X'_{\overline{k}}/B_{\overline{k}})$, and we apply Proposition~\ref{prop:nondominant_dimension} and Theorem~\ref{theo:dominant_dimension} to $M'$. Note that by Lemma~\ref{lemm:twobounded}, the difference between two anticanonical heights are uniformly bounded.

Let $\Sec(\mathcal X/B, h_0 \leq  h)$ be
\[
\Sec(\mathcal X/B, h_0  \leq h) = \bigsqcup_{\substack{\alpha \in N_1(\mathcal X_{\overline{k}})_{\mathrm{sec}, \mathbb Z}^{\mathrm{Gal}(\overline{k}/k)}  \\ h_0 \leq -K_{\mathcal X/B}.\alpha \leq h}} \Sec(\mathcal X/B, \alpha)
\]

Now we need the following result which is based on \cite[Theorem B.1]{DLTT25} and \cite[Theorem A]{FHL26}:

\begin{theo}[{\cite[Corollary 2.7]{Tani_dP4}}]
There exists a constant $\mathsf C_{\mathcal X_{\overline{k}}}'$ such that
\[
\mathfrak B(\Sec(\mathcal X/B, h_0 \leq h)) = \sum_i \dim \rH_{\text{\'et}, c}^i(\Sec(\mathcal X/B, h_0 \leq h), \mathbb Q_\ell)\leq \mathsf C_{\mathcal X_{\overline{k}}}'^{h+1}.
\]

\end{theo}
Now we apply \cite[Corollary 2.7]{Tani_dP4} twice.
 We have
\[
\mathfrak B(\Sec(\mathcal X/B, h_0 \leq h) \setminus \Sec(\mathcal V/B, h_0 \leq h)) \leq \mathfrak B(\Sec(\mathcal X/B, h_0 \leq h)) + \mathfrak B(\Sec(\mathcal V/B, h_0 \leq h)),
\]
and we apply \cite[Corollary 2.7]{Tani_dP4} to $\mathcal X$ and $\mathcal V$.
We set $\mathsf C_{\mathcal X_{\overline{k}}} = \mathsf C_{\mathcal X_{\overline{k}}}'+\mathsf C_{\mathcal V_{\overline{k}}}'$.

Combining this with the Grothendieck--Lefschetz trace formula and Deligne's estimates, we conclude
\[
N(\mathbb F_q, X \setminus V, h) = O(q^{h + \mathsf S_{\mathcal X_{\overline{k}}}} \mathsf C_{\mathcal X_{\overline{k}}}^{h+1}).
\]
Theorem~\ref{theo:mainII} follows from this.

\begin{proof}[Proof of Theorem~\ref{theo:mainI}]
By Lemma~\ref{lemm:semiample}, there exists a semi-ample model $\mathcal X$ over $\overline{k}$. Then our assertion follows from Theorem~\ref{theo:mainII}.
\end{proof}
\section{Appendix: Rational points on regular projective curves}
\label{sec:appendix}

Let $k$ be a finite field and $B$ be a smooth geometrically integral projective curve defined over $k$.
Let $K = K(B)$ be the global function field of $B$.
Let $C$ be a regular geometrically irreducible projective curve defined over $K$.
In this section, we consider the set $C(K)$ of rational points and its counting result.

\begin{lemm}
Suppose that $C$ is not geometrically reduced. Then $$C(K) = \emptyset.$$
\end{lemm}

\begin{proof}
This follows from Lemma~\ref{lemm:geometricallyreduced}.
\end{proof}

Thus from now on we assume that $C$ is geometrically integral.
Let $p_a(C)$ be the arithmetic genus of $C$ and $g(C)$ be the absolute genus of $C$, i.e., the geometric genus of the normalization of $C_{\overline{K}}$.
Then we have $g(C)\leq p_a(C)$. When $g(C) < p_a(C)$, we have the following theorem:
\begin{theo}[{\cite{Samuel} and \cite[Theorem 3]{Voloch}}]
Assume that $g(C) < p_a(C)$. Then $C(K)$ is a finite set.
\end{theo}

Thus from now on we may assume that $g(C) = p_a(C)$. In other words, $C$ is smooth over $K$.

\subsubsection*{Genus $0$}

We are interested in the counting result, so we may assume that $C(K)\neq \emptyset$. Fix a rational point $p \in C(K)$. Then the Riemann--Roch theorem tells us that the line bundle $\mathcal O(p)$ induces an isomorphism
\[
C \cong \mathbb P^1.
\]
Manin's conjecture in this case was proved by \cite{Dipippo} and \cite{Wan}.

\subsubsection*{Genus $1$}

In this case, the asymptotic was established using the theory of N\'eron--Tate canonical heights over global function fields as developed in \cite{Zimmer}. Using this, one can deduce N\'eron's asymptotic theorem as explained in \cite[Theorem B.6.3]{HS00}. In particular, the asymptotic is a logarithmic growth with respect to a multiplicative height.

\subsubsection*{Genus $\geq 2$.}

When $C$ is non-isotrivial, $C(K)$ is finite by the theorem of Samuel (\cite{Samuel--Mordell}).
So we may assume that $C$ is isotrivial. Then there is a finite extension $K'/K$ such that $C_{K'}$ descends to a smooth projective curve $C'$ defined over some finite field $k'$.
So we may assume that $C$ itself is a constant curve defined over $k$.
Then a $K$-rational point on $C$ corresponds to a morphism $B \to C$. There are only finitely many constant maps defined over $k$, so we may assume that $B \to C$ is dominant.
Let $k(C) \subset L \subset k(B)$ be the purely inseparable closure of $k(C)$ in $k(B)$.
We consider the corresponding regular projective curve
\[
B \to C_L \to C.
\] 
Then $B \to C_L$ is separable and $C_L \to C$ is purely inseparable.
Since the absolute genus of $C_L$ is equal to the absolute genus of $C$,
it follows from \cite[Chapter 2 Corollary 1]{Samuel} that there are only finitely many choices for $C_L$.
Then $C_L \to C$ is the iterative composition of the relative Frobenius.
Thus let $\mathsf N(d)$ be the number of degree $\leq d$ morphisms $B \to C$.
Then we have
\[
\mathsf N(d) = O(\log d).
\]
Thus such a contribution is negligible for Manin's conjecture.

\bibliographystyle{alpha}
\bibliography{stability}

\end{document}